\documentclass[pdflatex,sn-mathphys-num]{sn-jnl}

\usepackage[nolist]{acronym}
\usepackage{mathtools} 
\usepackage{paralist} 
\usepackage{pgfplots} 
\usepackage{siunitx} 
\usepackage{subcaption} 
\usepackage{tikz}
\usepackage{tikz-3dplot}
\usetikzlibrary{decorations.pathreplacing}
\usetikzlibrary{arrows.meta}
\usetikzlibrary{patterns, patterns.meta}

\usepackage{graphicx}%
\usepackage{multirow}%
\usepackage{amsmath,amssymb,amsfonts}%
\usepackage{amsthm}%
\usepackage{mathrsfs}%
\usepackage[title]{appendix}%
\usepackage{xcolor}%
\usepackage{textcomp}%
\usepackage{manyfoot}%
\usepackage{booktabs}%
\usepackage{algorithm}%
\usepackage{algorithmicx}%
\usepackage{algpseudocode}%
\usepackage{listings}%

\theoremstyle{thmstyleone}%
\newtheorem{theorem}{Theorem}
\theoremstyle{thmstyletwo}%

\theoremstyle{thmstylethree}%
\newtheorem{definition}[theorem]{Definition}

\begin{acronym}
    \acro{MOO}{multi-objective optimization}
    \acro{DM}{decision maker}
    \acro{GUI}{graphical user interface}
\end{acronym}

\newcommand{\imagedim}{n}

\newcommand{\nit}{n}
\newcommand{\approxqual}{\epsilon} 
\newcommand{\vecones}{e}  
\newcommand{\xdim}{m}

\newcommand{\effset}{\mathscr{E}}
\newcommand{\feasset}{\mathcal{X}} 
\newcommand{\imspace}{\mathcal{Y}} 
\newcommand{\innerapprox}{Y_I}
\newcommand{\nondomset}{\mathcal{N}}
\newcommand{\outerapprox}{Y_O}
\newcommand{\R}{\mathbb{R}}
\newcommand{\stddomcone}{\mathbb{R}^{\imagedim}_{\geq 0}}

\begin{document}

\title[30 years of MOO at Fraunhofer ITWM]{30 years of multi-objective optimization at Fraunhofer ITWM}


\author{\fnm{Michael} \sur{Bortz}}\email{michael.bortz@itwm.fraunhofer.de}
\author{\fnm{Ina} \sur{Lammel}}\email{ina.lammel@itwm.fraunhofer.de}
\author{\fnm{Mara} \sur{Schubert}}\email{mara.schubert@itwm.fraunhofer.de}
\author*{\fnm{Philipp} \sur{S\"uss}}\email{philipp.suess@itwm.fraunhofer.de}
\author{\fnm{Patrick} \sur{Schwartz}}\email{patrick.schwartz@itwm.fraunhofer.de}
\author{\fnm{Katrin} \sur{Teichert}}\email{katrin.teichert@itwm.fraunhofer.de}
\affil{\orgdiv{Department of Optimization}, \orgname{Fraunhofer Institute for Industrial Mathematics ITWM}, \orgaddress{\street{Fraunhofer Platz 1}, \postcode{67663}, \city{Kaiserslautern}, \country{Germany}}}


\abstract{Many decisions require balancing several conflicting criteria, which can be understood as optimizing several, rather than a single objective. \Ac{MOO} provides the mathematical framework for such trade-off decisions. However, in practical applications, the challenge lies not only in computing the Pareto front—the set of optimal solutions in the image space—but also in communicating its structure to decision makers in a way that renders trade-offs transparent and explorable. This article summarizes three decades of work on \ac{MOO} at Fraunhofer ITWM and presents a unified two-stage paradigm: (i) approximation of the Pareto front with explicit quality control, and (ii) real-time, interactive decision support via Pareto navigation.

In the first stage, we construct inner and outer approximations in objective space and quantify the approximation error using the $\epsilon$-indicator and the polyhedral gauge. For convex problems, an efficient polyhedral sandwiching algorithm based on weighted-sum scalarizations yields approximations with optimal convergence properties. For nonconvex, mixed-integer, and even discontinuous problems, a hyperboxing method built on Pascoletti–Serafini scalarizations provides suitable approximations. A hybrid scheme combines both approaches: sandwiching captures convex regions efficiently, while hyperboxing resolves nonconvex regions, often reducing the number of expensive function evaluations compared to hyperboxing alone.

In the second stage, these approximations are transformed into a decision-support tool: For convex fronts, navigation reduces to small linear programs on the polyhedral surrogate. For nonconvex fronts, Delaunay triangulations and ray tracing enable continuous, topology-respecting movements, and patch navigation extends the concept to mixed-integer problems. A slider-based user interface links intuitive preference changes to mathematically well-defined, quality-certified moves on the Pareto front. We illustrate the framework through applications in radiotherapy treatment planning and some distillation examples from chemical process engineering, demonstrating how mathematically rigorous \ac{MOO} methodology can be embedded into workflows for real-world problems.}




\maketitle

\section{Introduction}

In \ac{MOO}, the technical challenge is not only to compute efficient solutions but to communicate the structure of their topology - how they are interconnected - to a decision-maker (DM) in a way that makes trade-offs tangible. Given that there are typically many interesting solutions to practical \ac{MOO} problems, spanning large regions in the decision space, a very dense sampling of all possible trade-offs is out of the question. Moreover, any set of static sample points, however carefully chosen, rarely suffices for founded decision-making: it hides curvature and makes it hard to reason about marginal trade-offs. For many of the industry projects we conduct at the department of Optimization at the Fraunhofer ITWM, we have successfully applied and, over the years, refined the following two-stage approach: first construct a high-quality approximation of the Pareto front by computing efficient solutions (see Section \ref{sec:preliminaries}); then enable the DM to explore that approximation interactively, in real time, with clear guarantees on what is shown. This work outlines that approach and the interface we designed around it — Pareto navigation — together with the approximation machinery that keeps every interaction trustworthy.

Stage one is to approximate the Pareto front with explicit quality control. For convex and nonconvex problems we have our versions of the now very established sandwich methods that produce inner and outer approximations of the interesting Pareto set. Later chapters will go into more detail on the specific implementation. The important thing is that the gap between them quantifies the approximation quality: the closer the inner and outer approximations are, the better the quality. A key strength of our algorithms is that they operate entirely in the image space of the objective functions, making them efficiently applicable even to problems with a very large number of decision variables, such as radiotherapy treatment planning, which is discussed in more detail in Section \ref{sec:radio_therapy}.

The second stage is interaction. Our ambition is real-time exploration without launching new optimizations. We therefore interpolate “meaningfully” between the Pareto points gathered in stage one and visualize the outcomes with their trade-offs and quality certificates. The central challenge is that naive interpolation — especially straight-line mixes in objective space — can fall into dominated, and even infeasible regions, particularly in nonconvex areas. Therefore, we invented algorithms that respect the topology of the front when interpolating in objective space. The details are described in Section \ref{sec:navigation}. Here, the most important aspect is that we enforce Pareto efficiency up to the certified quality from the first stage at every interpolated point.

Combined, these two stages establish a system that outputs a continuous approximation of the Pareto front with a quality guarantee. The sparse representation of the front in stage one allows for efficient storage in memory, while the fast algorithms of stage two permit real-time querying and systematic traversal of the approximation of the continuous front.

What the user sees, is a user interface we call the Pareto Navigation. It lets the DM steer aspirations and get a feeling for the frontier. The user experiences the marginal trade-offs when navigating the front: watching the objectives rise and fall as the front is traversed provides a unique experience. The user interface is designed to highlight marginal rates of substitution: when selecting one objective to improve, how do all other objectives change? This makes the geometry of the front actionable: the DM is not just shown a point, but can interactively explore the cost of moving in each direction.

This interaction pays off in several ways. First, it preserves the DM’s agency. Instead of forcing a priori preferences into weights or other preference structures, the DM develops preferences by feeling the exchange rates along the front. This is crucial for user acceptance to use Pareto Navigation: in most practical applications, a DM does not exactly know what they want until they explored what is even possible. Second, it leverages computation already spent. The offline approximation becomes a real-time canvas; there is no need to solve new, large optimization problems for every tentative inquiry. Third, it is safe. Every shown point comes with a quantitative guarantee derived from inner and outer approximations.

\section{Preliminaries}\label{sec:preliminaries}
\ac{MOO} is used to model problems where different goals are in conflict with each other and a compromise between them needs to be found. The different goals are represented by a vector valued objective function $f: \R^{\xdim} \rightarrow \R^{\imagedim}$, leading to the \ac{MOO} problem:
\begin{equation}
    \begin{aligned}
        \min_x \quad &f(x) \\
        \text{s.t.} \quad &g_i(x)\leq 0 \quad \forall i=1,...,I,
    \end{aligned}
    \tag{MOO}
    \label{eq:MCO}
\end{equation}
where $I$ is the total number of constraints $g_i: \R^{\xdim} \rightarrow \R$. We refer to the feasible set described by these constraints as $\feasset = \{ x \mid g_i(x)\leq 0 ~\forall i=1,...,I\}$.
Since $f$ is vector valued, it is necessary to compare vectors to define what an optimal solution of \eqref{eq:MCO} is. For this comparison order relations can be used. Convex and pointed cones that contain zero induce such order relations. If they are used for this purpose in \ac{MOO}, we refer to them as domination cones. A very prominent domination cone is the standard domination cone $\stddomcone$. While nearly all definitions and our algorithms are generalizable for different domination cones, for ease of readability we will use the standard domination cone from now on. We will denote $y </\leq />/\geq \tilde{y}$ for $y, \tilde{y} \in \R^{\imagedim}$ if and only if $y_i </\leq />/\geq \tilde{y}_i~ \forall i=1,...,\imagedim$. 

The imposed order relation allows us to characterize the solution set of an \ac{MOO} problem as the pre-image of compromises between the individual objectives in which no objective can be improved without worsening another.
\begin{definition}[Definition 2.1 of \cite{Ehrgott05}]
    A point $x \in \feasset$ is an efficient point of \eqref{eq:MCO} if there is no $\Tilde{x} \in \feasset\setminus \{x\}$, such that $f(\Tilde{x}) \leq f(x)$, $f(\Tilde{x})\neq f(x)$. The set of efficient points is denoted as $\effset$. The point $f(x)$ is called non-dominated and the whole set of non-dominated points denoted as $\nondomset$.
\end{definition}

Alternative terms for a non-dominated point (when using the standard domination cone) are Pareto optimal point or Pareto point for short. The entirety of all Pareto optimal points $\nondomset$ is often called the Pareto front, while the set of efficient points $\effset$ is called the Pareto set. Pareto optimal points that are optimal in one of the objectives are called extreme compromises. Sometimes, it is useful to consider a particular superset of the efficient solutions and non-dominated points, respectively, as they may be more readily obtained computationally. These solutions are called weakly efficient, and their images weakly non-dominated.
\begin{definition}[Definition 2.24 \cite{Ehrgott05}] 
    A point $x \in \feasset$ is weakly efficient if there is no point $\Tilde{x} \in \feasset\setminus \{x\}$ such that $f(\Tilde{x}) < f(x)$. The point $f(x)$ is weakly non-dominated.
\end{definition}

A multi-objective optimization problem is called convex if it has convex objective functions evaluated over a convex feasible set (Definition~2.1.3 of~\cite{miettinen2012nonlinear}). This is a property that is very advantageous for approximating and exploring the Pareto front as will be discussed in the subsequent sections.

Multi-objective decision aiding strives to help a decision maker find their preferred compromise among the Pareto optimal solutions. Our tools to explore the Pareto set are discussed in Section \ref{sec:navigation}. Often, explicitly calculating every Pareto point is not possible, since there are simply too many, or even infinitely many. Instead the decision support is based on a representative set of Pareto optimal points. The requirements for obtaining such sets and our algorithms to calculate them are detailed in Section \ref{sec:approximation}.

\section{Pareto front approximation}
\label{sec:approximation}
Since the computation of Pareto points can be very costly, we aim at computing as few points as possible to find a good representation of the Pareto front. Then the whole front is approximated with the help of those points, so a decision maker is able to still explore the whole front.
For example, for convex Pareto fronts, the convex hull of the computed points consists of feasible points and is a useful surrogate of the Pareto front. 

\begin{figure}[h]
\begin{subfigure}[t]{0.3\textwidth}
  \centering \resizebox{\linewidth}{!}{\begin{tikzpicture}[x=1cm,y=1cm]
\draw[thick,->] (0,5.0) -- (5.5,5.0) node[anchor=north] {$f_1$};
\draw[thick,->] (5.0,0.2) -- (5.0,5.5) node[anchor=east] {$f_2$};

\fill (1,5) circle[radius=2pt];
\fill (2.5,2) circle[radius=2pt];
\fill (5,1) circle[radius=2pt];

\draw (1,5) -- (2.5,2);
\draw (2.5,2) -- (5,1);
\draw (1,5) -- (1,3.5);
\draw (1,3.5) -- (3.5,1);
\draw (3.5,1) -- (5,1);

\node[] at (4,1.8) {$\innerapprox^{\nit}$};
\node[] at (4,0.7) {$\outerapprox^{\nit}$};

\def\cx{5.25}
\def\cy{5.25}
\def\r{sqrt(145/8)}

\begin{scope}
  \clip (0,0) rectangle (5.0,5.0); 
  \draw[red, very thick] (5.25,5.25) circle[radius={sqrt(145/8)}];
\end{scope}

\end{tikzpicture}}
    \caption{Pareto front (red), inner and outer approximation\\~}
    \label{subfig:PFandapprox}
\end{subfigure}
\hfill
	\begin{subfigure}[t]{0.3\textwidth}
		\centering \resizebox{\linewidth}{!}{\begin{tikzpicture}[x=1cm,y=1cm]
\draw[thick,->] (0,5.0) -- (5.5,5.0) node[anchor=north] {$f_1$};
\draw[thick,->] (5.0,0.2) -- (5.0,5.5) node[anchor=east] {$f_2$};
\fill (1,5) circle[radius=2pt];
\fill (2.5,2) circle[radius=2pt];
\fill (5,1) circle[radius=2pt];
\draw (1,5) -- (2.5,2);
\draw (2.5,2) -- (5,1);
\draw (1,5) -- (1,3.5);
\draw (1,3.5) -- (3.5,1);
\draw (3.5,1) -- (5,1);
\node[] at (4,1.8) {$\innerapprox^{\nit}$};\node[] at (4,0.7) {$\outerapprox^{\nit}$};\fill (1,3.5) circle[radius=2pt] node[anchor=north east] {$s$};
\draw[thick,->] (1,3.5) -- (1.25,3.75) node[anchor=north] {$\vecones$};
\draw[dotted] (1,3.5) -- (1.5,4.0) node[anchor=south west] {$s + \epsilon \vecones$};
\fill (1.5,4.0) circle[radius=1pt];
\end{tikzpicture}}
	\caption{Visualization of the epsilon indicator of the extreme point $s$.}
    \label{subfig:epsind}
	\end{subfigure}
	\hfill
	\begin{subfigure}[t]{0.3\textwidth}
		\centering \resizebox{\linewidth}{!}{\begin{tikzpicture}[x=1cm,y=1cm]
\draw[thick,->] (0,5.0) -- (5.5,5.0) node[anchor=north] {$f_1$};
\draw[thick,->] (5.0,0.2) -- (5.0,5.5) node[anchor=east] {$f_2$};
\fill (1,5) circle[radius=2pt];
\fill (2.5,2) circle[radius=2pt];
\fill (5,1) circle[radius=2pt];
\draw (1,5) -- (2.5,2);
\draw (2.5,2) -- (5,1);
\draw (1,5) -- (1,3.5);
\draw (1,3.5) -- (3.5,1);
\draw (3.5,1) -- (5,1);
\node[] at (4,1.8) {$\innerapprox^{\nit}$};\node[] at (4,0.7) {$\outerapprox^{\nit}$};\fill (1,3.5) circle[radius=2pt] node[anchor=north east] {$s$};
\draw[dashed] (1,3.5) -- (5.0,5.0);
\fill (1.635,3.74) circle[radius=1pt] node[anchor=north west] {$\gamma(s) s$};
\end{tikzpicture}}
	\caption{Visualization of the polyhedral gauge of the extreme point $s$.}
    \label{subfig:polyhed_gauge}
	\end{subfigure}
	\caption{Visualization of a) a Pareto front and its approximations; b) the $\epsilon$-indicator and c) the polyhedral gauge, as can be determined by using the inner and the outer approximation.}
   
\label{fig:sandwiching_distance_measures}
\end{figure}
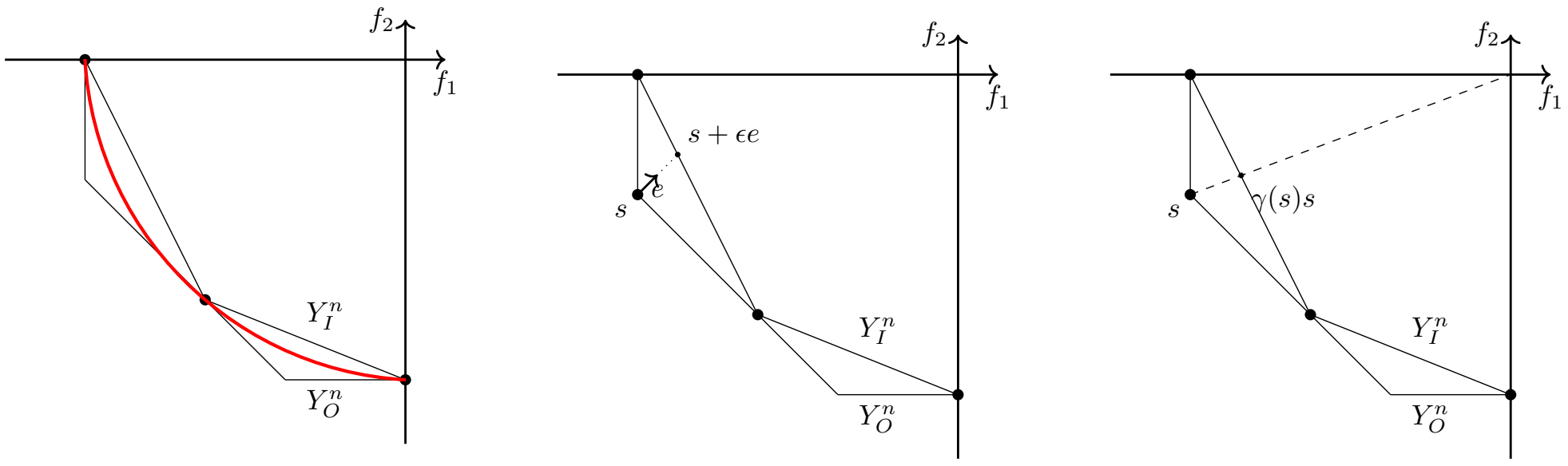

The basis of the iterative approximation algorithms that will be presented in the following is an inner and an outer approximation. They are constructed such that the outer approximation extended by the domination cone contains the Pareto front extended by the domination cone which then contains the inner approximation.
Depending on the properties of the \ac{MOO} problem, there are different ways to obtain inner and outer approximations.
They all fulfill the following definitions.
\begin{definition}
	A set $\outerapprox \subseteq \mathbb{R}^\imagedim$ is an \textit{outer approximation} of the set $Y\subseteq \mathbb{R}^\imagedim$  if for any $y \in Y$ there is a $\hat{y} \in \outerapprox$ such that $\hat{y} \leq y$ and if for all $y^O \in \outerapprox$ it holds that $y^O \notin Y + int(\mathbb{R}^{\imagedim}_{\geq 0})$.
	\label{def:outerapprox}
\end{definition}
\begin{definition}
	For a set $Y\subseteq \mathbb{R}^\imagedim$, the set $\innerapprox \subseteq Y + \mathbb{R}^{\imagedim}_{\geq 0}$ is an \textit{inner approximation} if for all $y \in Y$ there is a $\hat{y} \in \innerapprox $ such that $y \leq \hat{y}$. 
	\label{def:innerapprox}
\end{definition}
These definitions imply $\outerapprox + \stddomcone \supseteq Y + \stddomcone \supseteq \innerapprox + \stddomcone$, which is the intuition of the inner and outer approximation. Figure \ref{subfig:PFandapprox} shows a Pareto front with an inner and an outer approximation.

Pareto front approximation methods iteratively refine the efficient set by computing additional Pareto points in regions where the current approximation is most likely to deviate from the true Pareto front. Since the true Pareto front is generally unknown, sandwiching algorithms instead measure the distance between an inner and an outer approximation, using it as an upper bound on the approximation error. The general concept of a sandwiching algorithm is outlined in Algorithm \ref{alg:sandwiching_general}.

\begin{algorithm}[h]
	\caption{General sandwiching algorithm}
\label{alg:sandwiching_general}
	\begin{algorithmic}[1] 
		\State Compute an initial inner and outer approximation and the initial approximation quality.
		\While{Approximation quality is not sufficient} 
		\State Compute a new Pareto point 
		\State Update inner and outer approximation
		\State Compute the approximation quality 
		\EndWhile
	\end{algorithmic}
\end{algorithm}

Depending on the problem, different distance metrics that describe an relative or an absolute distance measure may be appropriate. Two such metrics used in our algorithms are the $\epsilon$-indicator and the polyhedral gauge.

The $\epsilon$-indicator, which is the Hausdorff distance with maximum norm between inner and outer approximation, is an absolute distance measure.
\begin{definition}[Definition 4.2.1 of \cite{Teichert.2013}]
    A set $Z\subseteq \R^{\imagedim}$ is an $\epsilon$-approximation of the set $Y \subseteq \R^{\imagedim}$ if for all $y \in Y$ there exists a $z \in Z$ such that $z \leq y + \epsilon \cdot e$, where $e$ is the one vector, i.e., $e= (1,...,1)^T \in \R^{\imagedim}$.
\end{definition}
\begin{definition}[Definition 4.2.2 of \cite{Teichert.2013}]
    The $\epsilon$-indicator value between the closed and non-empty sets $Y, Z \subseteq \R^{\imagedim}$ is denoted as $\epsilon(Y, Z)$. It is the smallest number $\epsilon\geq0$ such that $Z$ is an $\epsilon$-approximation of $Y$. 
\end{definition}

An alternative metric is the polyhedral gauge, which is a relative distance measure.
\sloppy \begin{definition}[Definition 2.1.1 of \cite{Klamroth.2003}, Definition 2.2.6 of \cite{lammel2024approximation}]
    Let $C\subset \R^{\imagedim}$, let $z$ be a point in $C$, and let $B$ be a polytope in $\R^{\imagedim}$ that contains the origin in its interior. Then the polyhedral gauge $\gamma$ of the point $z$ is defined as 
    \begin{equation}
        \gamma(z) \coloneqq \min\{\lambda\geq 0:z \in \lambda B\}.
    \end{equation}
    The polyhedral gauge of the set $C$ is defined as
    \begin{equation}
        \gamma(C) \coloneq \max_{z\in C} \gamma(z).
    \end{equation}
\end{definition}

 For both metrics, the epsilon indicator and the polyhedral gauge, their approximation using outer and inner approximations is illustrated in Figures \ref{subfig:epsind} and \ref{subfig:polyhed_gauge}, respectively.

In the following, we describe several approximation algorithms and the related inner and  outer approximations.

\subsection{Polyhedral sandwiching}
The polyhedral sandwiching algorithm is a powerful approximation algorithm for convex bounded Pareto fronts. This algorithm computes single Pareto points by solving a single-objective optimization problem using the weighted sum scalarization.
\begin{definition}[Equation 3.3 of \cite{Ehrgott05}]
\label{def:weighted_sum_scalarization}
	The \emph{weighted sum scalarization} of \eqref{eq:MCO} is given by
	\begin{equation} \label{eq:weighted_sum_scalarization}
		\min_{x\in\feasset} \sum_{i=1}^{\imagedim} \lambda_i f_i(x)
	\end{equation}
	with weights $\lambda=(\lambda_1,\ldots,\lambda_\imagedim)\in\mathbb{R}^\imagedim_\geq$.
\end{definition}

Note that every optimal solution of a weighted sum problem is a weakly efficient point (Theorem~3.4 of~\cite{Ehrgott05}) and for convex Pareto fronts, every Pareto optimal point is the solution of a weighted sum problem (Theorem~3.5 of~\cite{Ehrgott05}).
If the solution of the weighted sum scalarization problem for all extreme compromises is bounded, then the Pareto front is bounded (Chapter~5.1 of~\cite{ulus2018tractability}).

Let $y^1,\ldots,y^\nit$ be a set of non-dominated points that have already been computed. Exploiting convexity, we can define an inner and an outer approximation in the following way. 
The inner approximation is given by the convex hull of the non-dominated points, extended by the domination cone. After a new Pareto point $y^{\nit+1}$ has been computed, an inner approximation can be updated by determining the convex hull, denoted as $conv(\cdot)$, of the new point and the previous inner approximation:
\begin{align*}
    & \innerapprox^\nit := \text{conv}\{y^1,\ldots,y^\nit\}+\stddomcone, \\
    &\innerapprox^{\nit+1} = \text{conv}\{y^{\nit+1}, \innerapprox^\nit\}+\stddomcone . 
\end{align*}
The intersection of half-spaces supporting the non-dominated points and contain the Pareto front is an outer approximation.
After a new Pareto point $y^{\nit+1}$ has been computed, the outer approximation can be updated by cutting the previous outer approximation with the supporting half-space in the new Pareto point.
Let $HS(w^i, b^i):=\{z: (w^i)^T z \leq b^i\}$ be the supporting half-space of the Pareto point $y^i$ that contains the Pareto front. Then, the outer approximation is given by
\begin{align*}
    &\outerapprox^\nit := \bigcap_{i=1,\ldots,\nit}HS(w^i, b^i) \\
    &\outerapprox^{\nit+1} = HS(w^{\nit+1}, b^{\nit+1})\cap \outerapprox^\nit.
\end{align*}
The construction of inner and outer approximation are illustrated in Figure~\ref{subfig:PFandapprox}.

A crucial step in the polyhedral sandwiching algorithm is determining the approximation quality. The sandwiching algorithm is compatible with both, the $\epsilon$-indicator and the polyhedral gauge. For either of the metrics, an upper threshold of the approximation quality with the help of the outer and the inner approximation can be obtained by solving a set of linear programs.

However, when adding a new Pareto point to the approximation, the distance from an extreme point of the outer approximation to the inner approximation often does not change. To determine these cases, a simple criterion can be evaluated so that solving the linear program again is not necessary in most cases, see \cite{lammel2025efficient}.

The outer normal of the facet of the inner approximation where the maximal distance to the outer approximation is attained, is used as the weight in the weighted sum scalarization to compute the next Pareto point. 

Thus, the sandwiching algorithm can be interpreted as a strategy to chose the parameters of the weighted sum scalarization such that a Pareto front approximation can be computed in a very efficient way.

Under certain regularity conditions, the convergence rate of the sandwiching algorithm has been proven to be optimal \cite{lammel2024approximation}.

A strength of the sandwiching algorithm is its computational efficiency. Over the years, a very efficient implementation has been developed (e.g., \cite{lammel2025efficient, serna2011multiobjective}). Several extensions of this general sandwiching algorithm have been introduced. One generalization is the use of different domination concepts. Our implementation of the sandwiching algorithm supports the use of convex polyhedral ordering cones \cite{serna2011multiobjective}. 
This includes the use of trade-off bounds. Thus, if a decision-maker is already aware that some trade-offs are unacceptable or not interesting to them, then the respective part of the Pareto front is not approximated \cite{serna2009trade}. Yet another extension allows the approximation of the union of several convex Pareto fronts, e.g. from mixed-integer multi-objective convex optimization \cite{lammel2024patch}.

\subsection{Hyperboxing}

The previously discussed polyhedral sandwiching algorithm is a powerful method to find a good representation and approximation for convex \ac{MOO} problems. In reality, models are often non-convex, some variables might even be integers leading to mixed-integer problems, or the problems might be non-continuous. Hyperboxing refers to an alternative class of algorithms to approximate Pareto fronts. The conceptual idea is to divide the objective space into boxes - or hyperboxes in a space of higher dimension - depending on whether the area could still contain non-dominated points or if this cannot be the case. The remarkable property of these algorithms is their applicability to a wide range of problem classes, including the previously mentioned ones where other approximation algorithms struggle. In this section we introduce how the Hyperboxing algorithm developed and used by the Optimization department at the Fraunhofer ITWM works and what it can be used for.

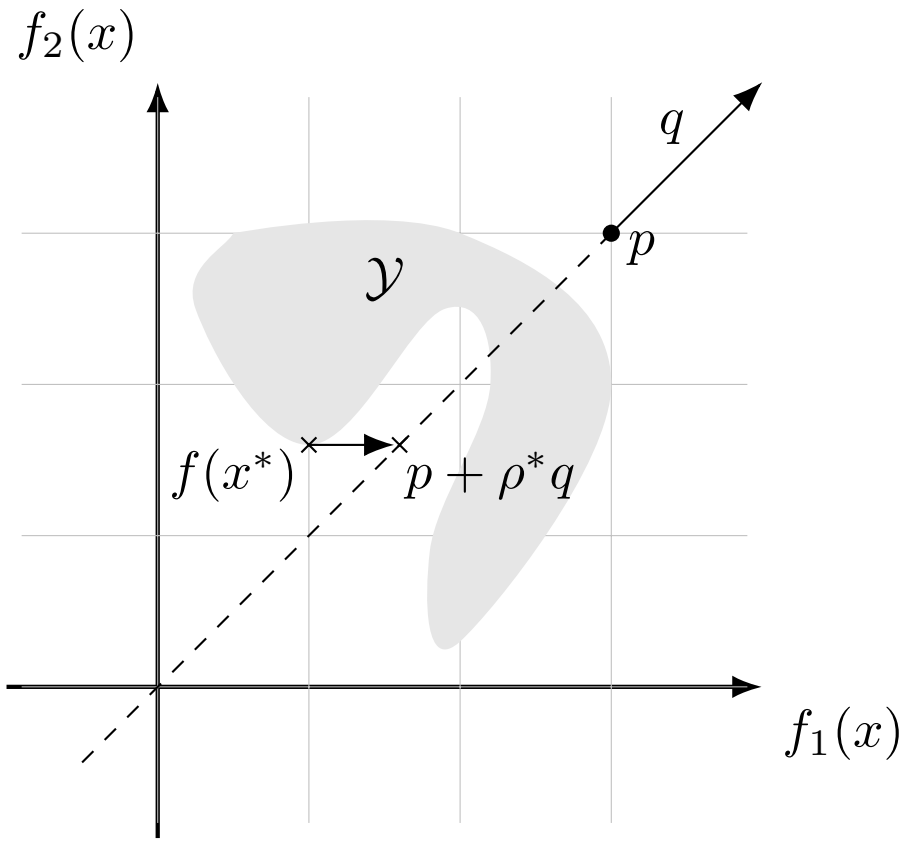
\begin{figure}[h]
	\centering
	\begin{tikzpicture}[>={Latex[length=2mm]}] 
		\draw[thick,->] (-1,0) -- (4,0) node[anchor=north west] {$f_1(x)$};
		\draw[thick,->] (0,-1) -- (0,4) node[anchor=south east] {$f_2(x)$};
		
		\draw[step=1cm,lightgray,very thin] (-0.9,-0.9) grid (3.9,3.9);
		\begin{scope}
			\clip (-1,-1) rectangle (4,4); 
			\fill[fill=gray!20] plot[smooth, tension=.7] coordinates {(0.5,3) (2,3) (3,2) (2, 0.3) (1.8,0.9) (2.2,2) (1.9,2.5) (1,1.6) (0.25, 2.5) (0.5,3) (0.5,3)};
		\end{scope}
		
		\node at (1.5, 2.7) {$\imspace$};
		
		\node[draw,circle,inner sep=1pt,fill] at (3,3){};
		\node at (3.2,2.9) {$p$};
		\draw[dashed] (-0.5,-0.5) -- (3,3);
		\draw[->] (3,3) -- (4.0,4.0);
		\node at (3.4, 3.7) {$q$};
		
		\node[mark size=2pt,color=black] at (1.6, 1.6) {\pgfuseplotmark{x}};
		\node at (2.2,1.4) {$p+\rho^* q$};

		\node[mark size=2pt,color=black] at (1,1.6) {\pgfuseplotmark{x}};
		\node at (0.5,1.4) {$f(x^*)$}; 
		
		\draw[->, shorten >=1pt] (1,1.6) -- node[above] {}(1.6, 1.6);
	\end{tikzpicture}
	\caption{Illustration of the Pascoletti-Serafini scalarization. The parameters $p$ and $q$ define a line. The optimal value $\rho^*$ of \eqref{eq:PS} corresponds to the point on this line that is the farthest from $p+q$ and is larger or equal than $f(x)$ for some $x \in \feasset$.}
	\label{fig:Pascoletti-Serafini}
\end{figure}

Like in the polyhedral sandwiching algorithm, we first need a way to scalarize our \ac{MOO} problem. The solutions of such scalarizations must be solutions of the \ac{MOO} problem and every solution of the \ac{MOO} problem must be the solution of one scalarization.
The latter is not given with the weighted sum scalarization for non-convex problems, as only solutions on the convex hull can be obtained. Consequently, we use a different scalarization for the Hyperboxing that fullfils these requirements also for non-convex problems: the Pascoletti-Serafini scalarization introduced in \cite{PascolettiSerafini.1984}.  
\begin{definition}
    The Pascoletti-Serafini scalarization PS(p, q) of \eqref{eq:MCO} with parameters $p \in \mathbb{R}^\imagedim$ and $q \in \mathbb{R}^{\imagedim}_{\geq 0}$ is 
    \begin{equation}
        	\begin{aligned}
			\min_{\rho, x} \quad &\rho \\
			\quad \text{s.t.}\quad & f(x) \leq p + \rho q, \\
		  \qquad ~~ 	&(\rho, x) \in \mathbb{R} \times \feasset.
		\end{aligned}
		\tag{PS(p,q)}
		\label{eq:PS}
    \end{equation}
\end{definition}
As visualized in Figure \ref{fig:Pascoletti-Serafini}, this scalarization can be interpreted as finding a point on a line defined by two parameters that is not smaller than some feasible point in the image space and the farthest away from point $p$, one of the parameters. The sandwiching algorithm in each iteration returned the weights for the subsequent weighted sum scalarization. Likewise, the Hyperboxing algorithm in each iteration returns the parameters $p$ and $q$ for the next Pascoletti-Serafini scalarization such that the $\epsilon$-indicator is improved the most. 

\begin{figure}
    \centering
		\begin{tikzpicture}
			\draw (0,0) rectangle (4,4); 
            \node[above right] at (4,4) {$p = b^u$};
			\draw (0,0) -- (4,4); 
			\fill (1,3) circle (0.07);
			\coordinate (P) at (1,3);
            \node[above left] at (P) {$F(x^*)$};
			\coordinate (S) at (3, 3);
            \node[below right]  at (S) {$p + \rho^* q$};
			\fill[opacity=0.3, fill=blue] (P) -- ++ (3,0) --++ (0,1) --++ (-3,0) -- cycle;
			\fill[opacity=0.3, fill=red] (S) -- ++ (-3, 0) --++ (0, -3) --++ (3, 0) --cycle;
			\draw[blue] (P) -- ++ (3,0);
			\draw[blue] (P) -- ++ (0,1);
			\draw[red] (S) --++(-3, 0);
			\draw[red] (S) -- ++ (0,-3);
			\node[mark size=2pt,color=black] at (0,3) {\pgfuseplotmark{x}};
			\node at (-0.2,3) {$g_1$};
			\node[mark size=2pt,color=black] at (3,0) {\pgfuseplotmark{x}};
			\node at (3,-0.2) {$g_2$};
			\node[mark size=2pt,color=black] at (1,4) {\pgfuseplotmark{x}};
			\node at (1,4.2) {$h_1$};
			\node[mark size=2pt,color=black] at (4,3) {\pgfuseplotmark{x}};
			\node at (4.3,3) {$h_2$};
            \node[below left]  at (0, 0) {$b^l$};
		\end{tikzpicture}
    \caption{Splitting of box $B=[b^l, b^u]$ in the Hyperboxing algorithm. The red area cannot contain other non-dominated points as these would contradict that $(x^*, \rho^*)$ is an optimal solution of \ref{eq:PS}. The blue area cannot contain further non-dominated points, as these would be dominated by $f(x^*)$. The maximal points of the remaining area are $h_1$ and $h_2$ and the minimal points $g_1$ and $g_2$, which are the corners of the next boxes.}
    \label{fig:box-splitting}
\end{figure}
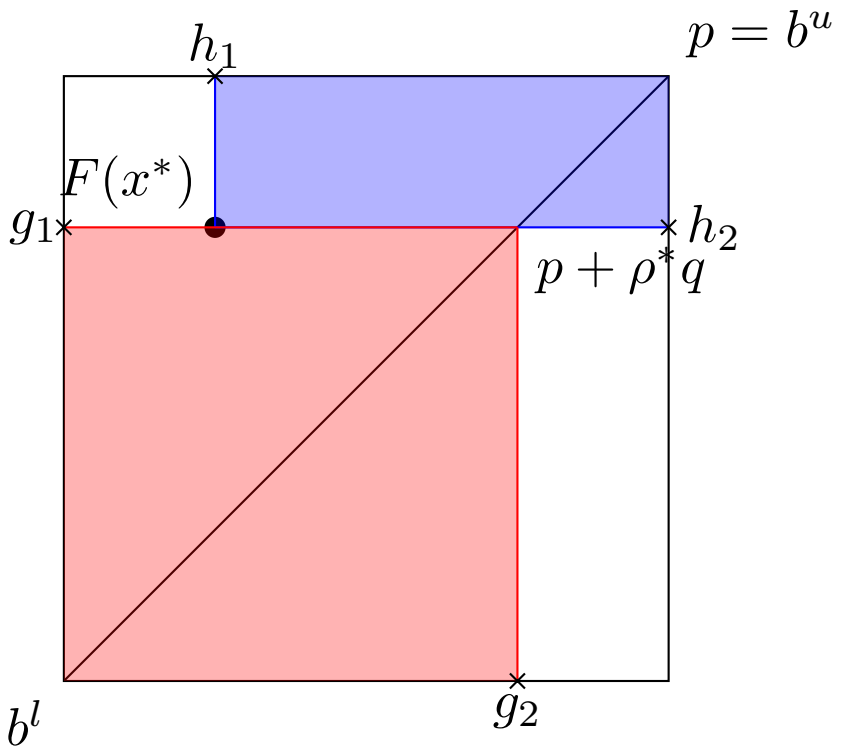

The boxes in the Hyperboxing algorithm can be described as $y_1 + \mathbb{R}_{\geq 0}^\imagedim \cap y_2 - \mathbb{R}_{\geq 0}^\imagedim$, where $y_1, y_2 \in \mathbb{R}^\imagedim$ and $y_1 \leq y_2$. The starting box for the algorithm can be chosen by the decision maker. Thus, their preferences can be considered here and it is possible to approximate only a part of the Pareto front, if it is previously known that not the whole front is of interest. The box is used to obtain the parameters $p$ and $q$. The upper corner, i.e., the largest point in the box in the sense of \ac{MOO}, is the point $p$ and the diagonal from the smallest point of the box to $p$ is used as direction $q$.
 The solution $(x^*, \rho^*)$ of \eqref{eq:PS} not only returns an efficient point $x^*$ of \eqref{eq:MCO}, but also a way to split the box. Due to the definition of non-dominated points, it is clear that there cannot exist another non dominated point that is in $f(x^*)+ \mathbb{R}_{\geq 0}^\imagedim$, as this point would be dominated by $f(x^*)$. There also cannot be another feasible point smaller than $p + \rho^* q$, as this would contradict that $(x^*, \rho^*)$ is an optimal solution of \ref{eq:PS}. Removing these two areas equals the step where the starting box is split into new boxes. The maximal and minimal points of the remaining area with respect to $\mathbb{R}_{\geq 0}^n$ are the upper and lower corners of the boxes that are used to describe the remaining search space. As such, we describe a box by its minimal corner $b^l$ and its maximal corner $b^u$ and use the notation $B=[b^l, b^u]$. Figure \ref{fig:box-splitting} shows how a box is split in the two dimensional case. The maximal minimal side length of the remaining boxes is an upper limit of the $\epsilon$-indicator as approximation quality. To reduce it further, the box with the largest minimal side length is chosen and is used to determine the parameters for the next scalarization. Algorithm \ref{alg:hyperboxing} is a pseudocode formulation of our hyperboxing algorithm.

\begin{algorithm}[htbp] 
	\caption{Hyperboxing Algorithm (Algorithm 5 \cite{Teichert.2013})}
	\label{alg:adapted_hyperboxing} 
	\begin{algorithmic}
		\algblockdefx[Input]{Input}{EndInput}
		{\textbf{input:}}
		{ }
		\algblockdefx[Output]{Output}{EndOutput}
		{\textbf{output:}}
		{ }
		\Input
		\begin{compactitem}
			\item \ac{MOO} problem
			\item Starting box $B_0 = [b^l,~b^u] \subseteq  \mathbb{R}^\imagedim$
			\item Target approximation quality $\epsilon>0$
            \item maximal number of representative points to calculate $t_h$
		\end{compactitem}
		\EndInput
		\Output
		\begin{compactitem}
			\item Set of (weakly) non-dominated points
		\end{compactitem}
		\EndOutput
		\algblock[Name]{Start}{End}
        \Start
		\State $\epsilon_{\mathcal{N}} \gets$ minimal sidelength of $B_0$
		\State Add smallest corner of startbox to minimal points $G$, largest corner to maximal points $H$
		\While{$\epsilon_{\mathcal{N}}>\epsilon$ and $t < t_h$} 
		\State Pick box $B=[g, h]$ with maximal minimal side length
		\State Solve PS(h, h-g)
        \State Update efficient points
		\State Update corners of boxes to reflect the new boxes according to PS solution (= splitting of Box $B$)
        \State Update approximation quality $\epsilon_{\mathcal{N}}$ and number of calculated points $t$
		\EndWhile
		\State \Return Set of efficient points, $\epsilon_{\mathcal{N}}$
		\End
	\end{algorithmic}
    \label{alg:hyperboxing}
\end{algorithm}

There are two main challenges when using the Hyperboxing algorithm. The first one is to handle the corner points and construct the boxes based upon them. This becomes increasingly more complex with an increasing dimension and with an increasing number of calculated points, as this also increases the number of boxes. In \cite{Dachert.2020} it is detailed how we efficiently handle the update of the corner points.

The second challenge is solving Pascoletti-Serafini scalarizations, as these suffer from bad conditioning. This is why the sandwiching algorithm is prefered whenever the problem structure allows it. Yet, the Hyperboxing algorithm is often necessary as it can handle such a wide range of problems including non-convex problems, mixed integer problems or non-continuous problems. We recently showed that the Hyperboxing algorithm can be extended beyond the standard orthant to larger, more general domination cones \cite{Schu25}, and preliminary  results indicate that this approach can be further generalized towards arbitrary proper domination cones. 
As such the Hyperboxing algorithm can be used as a powerful tool when the complicated structure of problems does not allow the use of other algorithms to approximate the Pareto front.
\subsection{Hybrid approximation}\label{sec:hybrid_approx}

To combine the advantages of the computational powerful polyhedral sandwiching algorithm and the versatile Hyperboxing algorithm, we developed the hybrid approximation. This method uses the polyhedral sandwiching algorithm to calculate non-dominated points that represent the convex hull of the Pareto front as good as possible. Subsequently, it switches to the Hyperboxing algorithm to fill in gaps of non-dominated points that cannot be found by the polyhedral sandwiching algorithm. As the points from polyhedral sandwiching are handed to the Hyperboxing, the result is a representation of the Pareto front with a guaranteed approximation quality as returned by the Hyperboxing algorithm. Now the Hyperboxing algorithm could proceed as above. 

\begin{figure}
    \centering
    \includegraphics[width=0.75\linewidth]{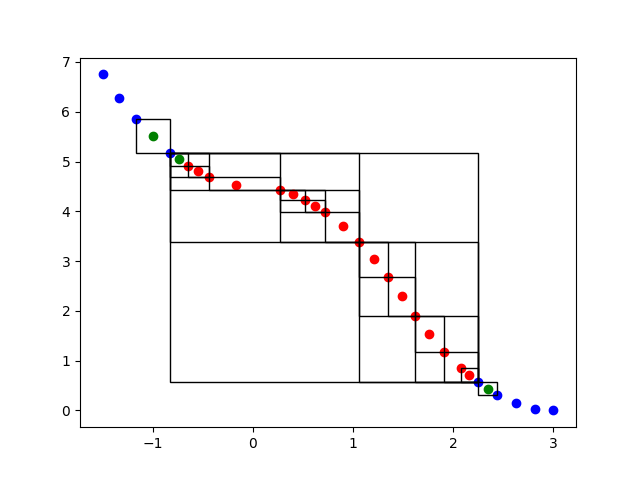}
    \caption{Representative points of a Pareto front calculated with the Hybrid approximation. Blue points are obtained from polyhedral sandwiching, red points from Hyperboxing and green points are convex combinations that are added. All boxes chosen by Algorithm \ref{alg:adapted_hyperboxing} are displayed.}
    \label{fig:HybAppExample}
\end{figure}

To prevent solving the numerically more challenging problem \eqref{eq:PS} in regions where the front is probably convex, we introduce the following heuristic. In each iteration, the Pascoletti-Serafini scalarization is first solved with respect to the convex hull, resulting in the following linear problem:
\begin{equation}
        	\begin{aligned}
			\min_{\rho \in \mathbb{R}, w \in \mathbb{R}_{\geq 0}^n} \quad &\rho \\
			\quad \text{s.t.}\quad & \sum_{i=1}^n w_i f(r_i) \leq p + \rho q, \\
		\end{aligned}
		\tag{linPS(p,q)}
		\label{eq:linPS}
\end{equation}
where $f(r_i)$ are the previously calculated representative points on the Pareto front. Let the optimal weights in \eqref{eq:linPS} be given by $ w^* $. A convexity check of all objectives and constraints at the point $ \hat{x} := \sum_{i=1}^n w_i^* r_i $ gives a quick indication if the Pareto front is convex in that region, and we solve the non-linear Pascoletti-Serafini scalarization only if this is not the case. Otherwise, we add $ f(\hat{x}) $ to the Hyperboxing algorithm, effectively closing the largest box, and proceed. Algorithm \ref{alg:HybApp} describes these steps. 
Figure \ref{fig:HybAppExample} shows an example where the Pareto front is calculated by the hybrid approximation. The points are colored differently depending on the step in the hybrid approximation that returned them. Notably, on the convex hull of the Pareto front no non-linear Pascoletti-Serafini Problem needs to be solved. Yet, due to the Hyperboxing algorithm no gaps remain in the representation of the front.

\begin{algorithm}[htbp]           
	\caption{Hybrid approximation}          
	\label{alg:two_step_approach} 
	\begin{algorithmic}
		\algblockdefx[Input]{Input}{EndInput}
		{\textbf{input:}}
		{ }
		\algblockdefx[Output]{Output}{EndOutput}
		{\textbf{output:}}
		{ }
		\Input
		\begin{compactitem}
			\item MOO problem
			\item Desired threshold for approximation quality $\approxqual_d$
			\item Maximal number of representation points to calculate with polyhedral sandwiching $t_s$
            \item Maximal number of representation points to calculate with Hyperboxing $t_h$
            \item Startbox for Hyperboxing $B_0$
		\end{compactitem}
		\EndInput
		\Output
		\begin{compactitem}
			\item set of (weakly) non-dominated points
		\end{compactitem}
		\EndOutput
		\algblock[Name]{Start}{End}
		\Start
		\State $X_S \gets$ Solve polyhedral sandwiching($\approxqual_d, t_s$)
		\State Setup Hyperboxing($B_0$, $\approxqual_d$, $t_h$)
        \State Add points $f(X_S)$ to Hyperboxing and update boxes accordingly
        \State $t \gets 0$
        \While{$\approxqual > \approxqual_d$ and $t<t_h$}
            \State Select box $B_m$ with maximal minimal side length 
            \State $\sum_i w_i f(x^*_i), \rho^* \gets $Solve \ref{eq:linPS} with parameters from box $B_m$ 
            \If{Convex: $f( \sum_i w_i(x_i^*)) \leq \sum_i w_i f(x^*_i)$}\State $X \gets  \sum_i w_i x_i^*$
            \State Add $ f(\sum_i w_i x_i^*)$ to Hyperboxing
            \Else  ~Nonconvex: 
            \State $(z^*, \Tilde{\rho}^*) \gets $ Solve \ref{eq:PS} based on the real problem
            \State $X \gets z^*$
            \State $t \gets t+1$
        \EndIf
        \State Updated Boxes according to $F(X)$
        \EndWhile
		\State \Return $X$, approximation quality $\approxqual$
		\End
	\end{algorithmic}
    \label{alg:HybApp}
\end{algorithm}

\section{Pareto navigation}
\label{sec:navigation}

Following \cite{AllEhr17}, navigation denotes an interactive decision-making procedure in which a \ac{DM}, supported by a decision support system, traverses a set of candidate points in objective space (the navigation set) with the aim of identifying a single most preferred Pareto optimal solution.

Early work on navigation is exemplified by Pareto Race \cite{KorWal88}, where the \ac{DM} steers a search direction while the system continuously projects this direction onto the Pareto front. A major advance was the introduction of explicit polyhedral approximations of the Pareto front, constructed from relatively few Pareto points, which enable fast navigation even for higher-dimensional and computationally expensive problems.  \cite{MonKue08} first realized this for convex Pareto fronts, where specific movements on the polyhedral approximation are computed via parametric linear programming. Pareto Navigator \cite{EskMie10} adopts a similar idea for nonlinear convex (and mildly nonconvex) problems, and Nonconvex Pareto Navigator \cite{HarMie19} generalizes it to fully nonconvex fronts using PAINT-type interpolations and mixed-integer formulations. In contrast, NAUTILUS \cite{MieEsk10} and its variants do not rely on a polyhedral approximation: the \ac{DM} starts from the nadir point and iteratively generates solutions that dominate the previous one, progressively shrinking the set of attainable objective ranges while converging to a final Pareto-optimal solution.

\subsection{Real-time decision making}

ITWM's navigation methods, originating from \cite{MonKue08}, operate on an explicit polyhedral approximation of the Pareto front, where the approximating polyhedron's vertices are generated by one of the approximation algorithms described in Section \ref{sec:approximation}. If the algorithm's achieved approximation error is sufficiently small, the resulting polyhedron can be regarded as a close surrogate of the true Pareto front.

During the navigation, the polyhedral approximation is traversed by the \ac{DM} through a \ac{GUI}. Using the \ac{GUI}, the \ac{DM} interactively communicates their requests, e.g. the wish to improve a particular objective. In response to their request, a new Pareto optimal point is proposed to the \ac{DM}. Since all computationally expensive optimizations have been performed upfront and navigation requests reduce to small linear problems on the polyhedral approximation, responses are effectively real‑time: the \ac{DM} can explore trade‑offs and select a preferred solution without waiting for re‑optimizations, completing the decision process essentially “in one go”. This uninterrupted workflow is particularly important in time‑restricted applications such as radiotherapy treatment planning.

\subsection{Navigating a convex polyhedral approximation}
\label{subsec:convex_navigation}

In ITWM's navigation, the request of the \ac{DM} to improve a currently chosen point in one of the objectives is translated into an optimization problem to find a new point on the polyhedral approximation satisfying the request. The request may additionally entail that no other objective is deteriorated beyond a certain imposed bound. If the polyhedral approximation is convex, this optimization problem is a linear problem \cite{MonKue08, EskMie10}. 

We call the point currently chosen by the \ac{DM} the \emph{reference point} and denote it with $y^R$. If $j$ is the index of the objective to be improved and $\tau$ is the target value to be achieved in the $j$-th objective, the following linear program is solved \cite{MonKue08}:  

\sloppy \begin{definition}[Convex navigation LP]
\label{def:convex_navigation_lp}
\begin{subequations}\label{eq:sel_lin}
\begin{align}
  \min_{v,s,z}\; z
  \label{eq:sel_lin_obj}\\[0.5em]
\text{s.t.}\quad
  (Y\!v )_i - y^R_i + s_i &= z, && \forall i \in \{1,\dots,n\} \setminus \{j\}, \label{eq:sel_lin_max} \\
  (Y\!v )_j &= \tau, \label{eq:sel_lin_fixj} \\
  Y\!v  &\le b, \label{eq:sel_lin_bounds} \\
  \sum_{l=1}^m v_l &= 1, \label{eq:sel_lin_simplex} \\
  v &\ge 0,\quad s \ge 0. \label{eq:sel_lin_nonneg}
\end{align}
\end{subequations}
\end{definition}

\noindent Here $Y = (y^1|\dots|y^m)$ is the matrix of the precomputed Pareto optimal points, so that for convex coefficients $v$, $Y\!v $ is a linearized objective vector on the convex hull of $Y$. The coefficients $v^*$ from an optimal solution $(v^*, s^*, z^*)$ then define the new point $Y\!v ^*$. Constraint \eqref{eq:sel_lin_fixj} ensures this point satisfies the request by meeting the target value $\tau$ in the $j$-th objective. Constraint \eqref{eq:sel_lin_bounds} guarantees that imposed bounds on all objectives are met. Constraints \eqref{eq:sel_lin_simplex} and \eqref{eq:sel_lin_nonneg} define $v$ as convex coefficients and $s$ as positive slack variables. From constraint \eqref{eq:sel_lin_max}, it follows that the objective $z \in \mathbb{R}$ represents the maximum deterioration over all objectives $i \in \{1,\dots,n\} \setminus \{j\}$ for the point $Y\!v $ compared to the reference point $y^R$. This means that from all possible points $Y\!v $ that meet the target value $\tau$ in the $j$-th objective and fulfill all imposed bounds, the linear program selects the one where the maximal deterioration over all other objectives is minimized, i.e., where the trade-offs are distributed as evenly as possible.

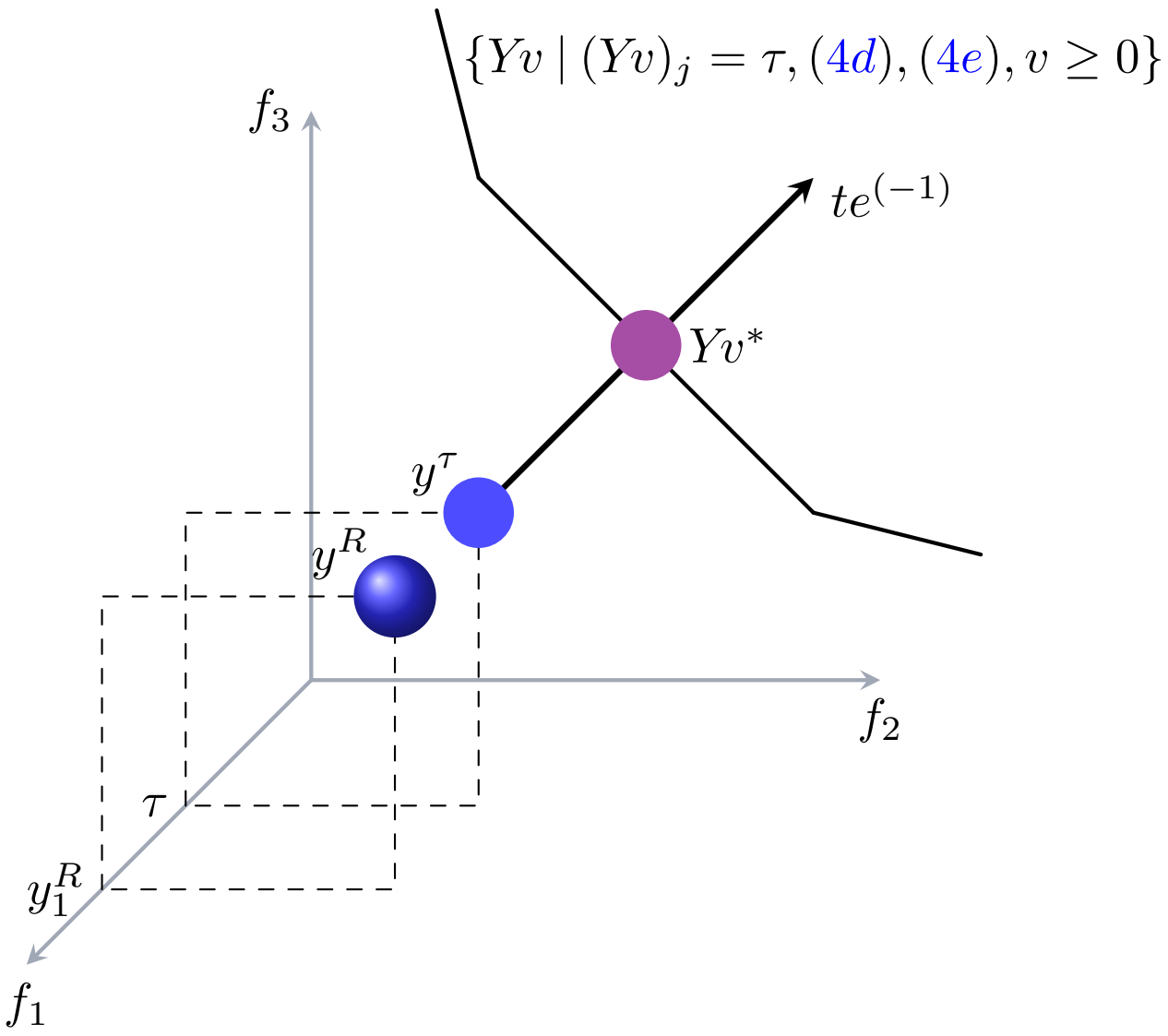
\begin{figure}
    \centering
    \definecolor{coldgray}{RGB}{120,130,150} 
    {\begin{tikzpicture}[
    >=stealth,
    line cap=round,
    line join=round,
    scale=1.2
]
\draw[->,thick,coldgray!70] (0,0) -- (3.4,0) node[below,black] {$f_2$};
\draw[->,thick,coldgray!70] (0,0) -- (0,3.4) node[left,black]  {$f_3$};
\draw[->,thick,coldgray!70] (0,0) -- (-1.7,-1.7) node[below,black]  {$f_1$};
\coordinate (A) at (1,1); 
\coordinate (B) at (2,2); 
\coordinate (C) at (3,3); 
\coordinate (D) at (3,1);
\coordinate (E) at (1,3);
\coordinate (F) at (4,0.75);
\coordinate (G) at (0.75,4);
\draw[dashed] (-0.75,-0.75) rectangle (1,1);
\draw[dashed] (-1.25,-1.25) rectangle (0.5,0.5);
\draw[-,thick,black] (D) -- (E);
\draw[-,thick,black] (D) -- (F);
\draw[-,thick,black] (E) -- (G);
\draw[->,very thick,black] (A) -- (C);
\fill[blue!70]   (A) circle (6pt);
\fill[violet!70] (B) circle (6pt);
\shade[ball color=blue!80] (0.5,0.5) circle (7pt);
\node[left]  at (-1.25,-1.25) {$y^{R}_1$};
\node[left]  at (-0.75,-0.75) {$\tau$};
\node[above left]  at (0.45,0.5) {$y^R$};
\node[above left]  at (A) {$y^{\tau}$};
\node[right]  at (2.15,2) {$Y\!v^*$};
\node[right]  at (0.8,3.7) {$\{Y\!v \: | \: (Y\!v)_j = \tau, (\ref{eq:sel_lin_bounds}), (\ref{eq:sel_lin_simplex}), v \ge 0 \}$};
\node[right]  at (3,2.9) {$te^{(-1)}$};
\end{tikzpicture}}
    \caption{Geometrical interpretation of the convex navigation LP \eqref{eq:sel_lin}, illustrated for three minimizing objectives. From the currently navigated point $y^R$, the \ac{DM} wants to improve $f_1$ to the value $\tau$. This request defines the unobtainable point $y^{\tau}$, from which the new point $Y\!v^*$ is calculated by a diagonal projection on the polyhedral approximation in the subspace $\{y \: | \: y_j = \tau\}$.}
    \label{fig:convex_navigation}
\end{figure}

A geometrical interpretation of the outcome from the LP is the following. From the \ac{DM}'s request, a locally ideal, unobtainable point $y^{\tau}$ is defined by
\begin{equation}
y^{\tau}_i:=
\begin{cases}
  y^R_i,      & \text{if } i \neq j,\\
  \tau,       & \text{if } i = j.
\end{cases}
\label{eq:local_ideal_point}
\end{equation}
The point $y^{\tau}$ is contained in the subspace $\{y \: | \: y_j = \tau\}$, and the LP then operates within this subspace. Assuming no slack, the new point $Y\!v^*$ is the intersection of the line $y^{\tau} + te^{(-j)}$ with the polyhedral approximation (where $e^{(-j)}$ equals one in all but the $j$-th entry, which is zero). Figure \ref{fig:convex_navigation} illustrates this idea.

\subsection{Non-convex navigation}
\label{subsec:non_convex_navigation}

The new point $Y\!v^*$ derived from the convex navigation LP \eqref{eq:sel_lin} always lies on the convex hull of the sampled Pareto points $\{y^1,\dots,y^m\}$. If the true Pareto set contains non-convex regions, any non-convex polyhedral approximation spanned by these points will differ from their convex hull, so LP \eqref{eq:sel_lin} is no longer appropriate. In this case we follow the triangulation–based navigation approach of Nowak et al \cite{NowKue20,NowTei23}.

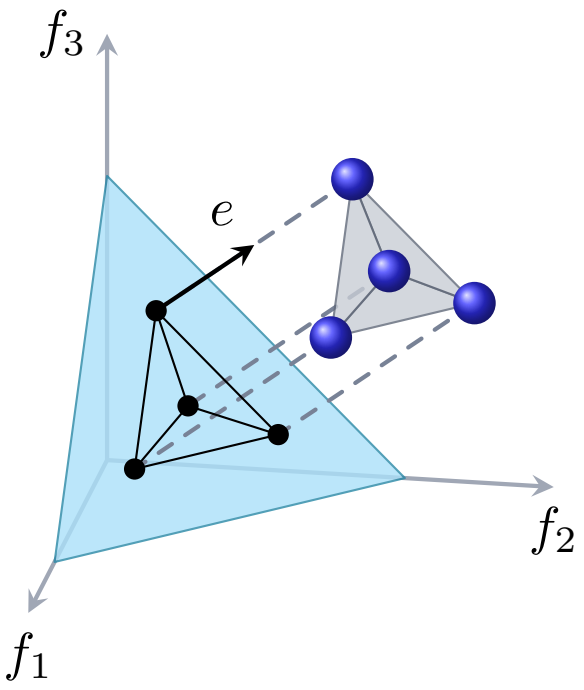
\begin{figure}[h!]
    \centering
    \definecolor{coldgray}{RGB}{120,130,150} 
    \tdplotsetmaincoords{70}{100}
    {\begin{tikzpicture}[
    tdplot_main_coords,
    >=stealth,
    line cap=round,
    line join=round,
    scale=2
]
\draw[->,thick,coldgray!70] (0,0,0) -- (1.5,0,0) node[below,black] {$f_1$};
\draw[->,thick,coldgray!70] (0,0,0) -- (0,1.5,0) node[below,black]  {$f_2$};
\draw[->,thick,coldgray!70] (0,0,0) -- (0,0,1.5) node[left,black]  {$f_3$};
\filldraw[cyan!30,draw=cyan!60!black,opacity=0.8]
  (1,0,0) --
  (0,1,0) --
  (0,0,1) -- cycle;
\coordinate (A) at (1.41,1,1);
\coordinate (B) at (1,1.41,1);
\coordinate (C) at (1,1,1.41);
\coordinate (D) at (1.15,1.15,1.15);
\coordinate (E) at (0.61,0.2,0.2);
\coordinate (F) at (0.2,0.61,0.2);
\coordinate (G) at (0.2,0.2,0.61);
\coordinate (H) at (0.33,0.33,0.33);
\draw[dashed,thick,coldgray!100] (A) -- (E);
\draw[dashed,thick,coldgray!100] (B) -- (F);
\draw[dashed,thick,coldgray!100] (C) -- (G);
\draw[dashed,thick,coldgray!100] (D) -- (H);
\filldraw[fill=coldgray!40,draw=coldgray!80!black,opacity=0.8]
  (A) -- (B) -- (D) -- cycle;
\filldraw[fill=coldgray!40,draw=coldgray!80!black,opacity=0.8]
  (B) -- (C) -- (D) -- cycle;
\filldraw[fill=coldgray!40,draw=coldgray!80!black,opacity=0.8]
  (C) -- (A) -- (D) -- cycle;
\shade[ball color=blue!80] (A) circle (2pt);
\shade[ball color=blue!80] (B) circle (2pt);
\shade[ball color=blue!80] (C) circle (2pt);
\shade[ball color=blue!80] (D) circle (2pt);
\draw[-,thin] (E) -- (F) -- (G) -- cycle;
\draw[-,thin] (E) -- (H);
\draw[-,thin] (F) -- (H);
\draw[-,thin] (G) -- (H);
\fill[black] (E) circle (1pt);
\fill[black] (F) circle (1pt);
\fill[black] (G) circle (1pt);
\fill[black] (H) circle (1pt);
\draw[->,thick,black] (G) -- (0.6,0.6,1.01) node[above left] {$e$};
\end{tikzpicture}}
    \caption{Creation of a non-convex polyhedral approximation, illustrated for three minimizing objectives. The Pareto optimal points are projected onto a hyperplane orthogonal to $e$. There, a Delaunay triangulation is performed, defining the simplices of the polyhedral approximation.}
    \label{fig:non_convex_navigation}
\end{figure}

In the convex case, the polyhedral surrogate of the Pareto front is implicitly given by the convex hull of $\{y^1,\dots,y^m\}$ within the LP formulation itself. For non‑convex fronts, we must first construct an explicit polyhedral surrogate from the Pareto optimal points. To this aim, the points are projected along the direction of simultaneous improvement $e = (1,\dots,1)$ onto a hyperplane orthogonal to $e$. In this projected, $(n-1)$-dimensional space, a Delaunay triangulation is computed (see Figure \ref{fig:non_convex_navigation}). The resulting triangulation is then lifted back to the original $n$-dimensional objective space, where now each simplex defines a local linear approximation of the Pareto front. The union of these simplices yields a continuous piecewise‑linear surrogate representing the globally non‑convex front.

With this explicit polyhedral approximation available, navigation retains the same geometric spirit as in the convex case. A request by the \ac{DM} to change a particular objective $j$ to the value $\tau$ is first translated into the locally ideal point $y^{\tau}$ as defined in (\ref{eq:local_ideal_point}). Starting in $y^{\tau}$, a ray is shot in direction $e^{(-j)}$ that preserves the chosen objective value $\tau$. For a set of candidate simplices, intersection with this ray is tested by solving a small linear system until an intersection is found. If the ray misses the triangulation completely, a small linear program is solved instead to project $y^{\tau}$ back onto the triangulation. Efficient spatial indexing (kd‑trees) over the simplices allows intersection tests in time logarithmic in the number of simplices, enabling real‑time response and maintaining interactive, real‑time navigation also in the non‑convex case.

The navigation concept proposed in \cite{NowKue20} addresses non-convex but connected Pareto fronts of \ac{MOO} problems with purely continuous decision variables. In contrast, mixed-integer \ac{MOO} problems feature both continuous and discrete (integer or binary) decision variables. In \cite{ColBon21} a tailored navigation approach -- \emph{patch navigation} -- is presented to target particular mixed-integer \ac{MOO} problems, namely those where the number of feasible integer assignments is small and the objectives are convex with respect to the continuous decision variables. In this particular setting, every fixed assignment of the integer variables induces a separate convex Pareto front, referred to as a patch. Each patch can be efficiently approximated, for example via polyhedral sandwiching, and locally explored using the convex navigation framework described in Section~\ref{subsec:convex_navigation}. The resulting global Pareto front is the union of the non-dominated parts of all patches. This "patched" front can be highly non-convex and even have gaps if patches do not overlap. To address this, \cite{ColBon21} extend the convex navigation paradigm to permit smooth transitions between the non-dominated regions of different patches. They also address the navigation behavior when an integer configuration is deactivated (i.e. the associated patch is removed from the global front), which may require a navigation move from the deactivated to an adjacent patch. Conversely, if an integer configuration is activated again, a navigation move onto the associated patch may be indicated.

\subsection{Slider UI} 

As detailed in Sections \ref{subsec:convex_navigation} and \ref{subsec:non_convex_navigation}, navigation requests that modify the currently navigated point are specified by three components: which objective $j$ to change, the target value $\tau$ for that objective, and the bounds $b$ imposed on the remaining objectives. This preference information must be obtained from the \ac{DM} in an efficient and intuitive manner. In our approach, it is collected via a set of specially designed sliders, one for each objective. Each slider contains two drag-able control elements: the \emph{selector} for changing the target value $\tau$, and the \emph{restrictor} for changing the bound. The corresponding user interactions are referred to as \emph{selection} and \emph{restriction}, respectively. 

\begin{figure}[h!]
    \centering
    \definecolor{coldgray}{RGB}{120,130,150} 
    \definecolor{coldgreen}{RGB}{17,240,180}
    \definecolor{coldred}{RGB}{255,19,123}
    {\begin{tikzpicture}[x=1cm,y=1cm]
\fill[coldgray!80,rounded corners=2pt] (0,0) rectangle (10,0.6);
\fill[white,rounded corners=2pt]   (0.3,0.1) rectangle (9.7,0.5);
\draw[-] (0.3,0.3) -- (9.7,0.3);
\foreach \x in {0.7,1.7,2.7,3.7,4.7,5.7,6.7,7.7,8.7,9.3}
  \draw[black] (\x,0.2) -- (\x,0.4);
\fill[coldgray!70,opacity=0.5] (0.3,0.1) rectangle (2,0.5);
\fill[coldgreen!90,opacity=0.5] (5.0,0.1) rectangle (6,0.5);        
\fill[coldgray!90,opacity=0.7] (8.2,0.1) rectangle (9.7,0.5); 
\fill[pattern={Dots[radius=0.6pt, distance=2pt]}, pattern color=coldgreen!90] (4,0.1) rectangle (5,0.5);
\fill[coldgray!40,rounded corners=2pt,draw=black] (4.9,0.05) rectangle (5.1,0.55);   
\fill[coldgray!40,rounded corners=1pt,draw=black] (8.0,0) -- (8.2,0) -- (8.2,0.6) -- (8.0,0.6) -- (8.0,0.5) -- (8.1, 0.5) -- (8.1,0.1) -- (8.0,0.1) -- cycle; 
\fill[coldgray!80,rounded corners=2pt] (0,-1) rectangle (10,-0.4);
\fill[white,rounded corners=2pt]   (0.3,-0.9) rectangle (9.7,-0.5);
\draw[-] (0.3,-0.7) -- (9.7,-0.7);
\foreach \x in {0.7,1.7,2.7,3.7,4.7,5.7,6.7,7.7,8.7,9.3}
  \draw[black] (\x,-0.8) -- (\x,-0.6);
\fill[coldgray!70,opacity=0.5] (0.3,-0.9) rectangle (3,-0.5);
\fill[coldred!90,opacity=0.4] (5.5,-0.9) rectangle (7,-0.5);        
\fill[coldgray!90,opacity=0.7] (8.7,-0.9) rectangle (9.7,-0.5); 
\fill[pattern={Dots[radius=0.6pt, distance=2pt]}, pattern color=coldred!90] (7,-0.9) rectangle (7.5,-0.5);
\fill[coldgray!40,rounded corners=2pt,draw=black] (6.9,-0.95) rectangle (7.1,-0.45);   
\fill[coldgray!40,rounded corners=1pt,draw=black] (8.5,-1) -- (8.7,-1) -- (8.7,-0.4) -- (8.5,-0.4) -- (8.5,-0.5) -- (8.6, -0.5) -- (8.6,-0.9) -- (8.5,-0.9) -- cycle; 
\draw[black,very thick, decorate,decoration={brace,amplitude=5pt}]
  (0.3,0.8) -- (2,0.8);
\draw[->, very thick, black] (8.1,1) -- (8.1,0.7);
\draw[->, very thick, black] (5,1.5) -- (5,0.7);
\draw[->, very thick, black] (5.8,1) -- (5.8,0.7);
\draw[->, very thick, black] (4.2,1) -- (4.2,0.7);
\node[above,font=\small] at (8.5,1) {restrictor};
\node[above,font=\small] at (5,1.5) {selector};
\node[above,font=\small] at (6.2,1) {last move};
\node[above,font=\small] at (3.9,1) {forecast};
\node[above,font=\small] at (1.1,1) {implicit bound};
\end{tikzpicture}}
    \caption{Illustrative slider panel for navigation with two minimization objectives. Moving a selector to the left improves the corresponding objective, while adjusting the restrictors modifies the implicit bounds. The last navigation step —- improvement of the first objective —- is highlighted in solid color, and a forecast for further improving the first objective is indicated with a patterned fill.}
    \label{fig:slider_panel}
\end{figure}
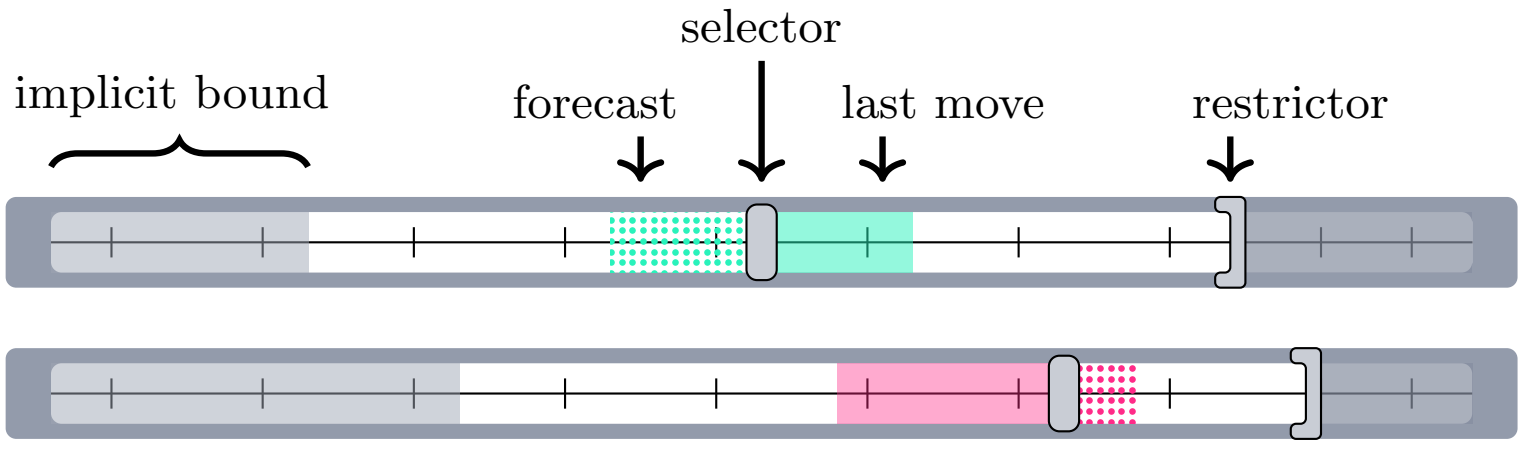

Several visual cues help the DM understand the effects of these interactions. Neutral (white) background indicates the attainable range of each objective under the current restrictions, while unattainable parts appear grayed-out. Parts of the slider range are either directly cut off by the restrictor, or are implicitly rendered unattainable by the restrictions imposed on other objectives (so-called \emph{implicit bounds}). To visualize recently incurred changes, the segment of the slider track between the previous and current selector positions is filled with a highlight color. In a similar fashion, a local trade-off forecast shows the consequences of a potential move when the selector is clicked, allowing the DM to contemplate a move in advance. An illustration of the slider panel is given in Figure~\ref{fig:slider_panel}. In the following, we detail the user interactions and their effects.

\noindent\textbf{Selection:}
The selector is dragged along the slider to request an improvement of the corresponding objective: for a minimization objective, the DM moves the selector to the left to ask for a smaller value; for a maximization objective, to the right to ask for a larger value. By design, the selector can only be moved over attainable values; values that are unattainable under the current restrictions cannot be reached.

Dragging a selector invokes the convex navigation LP (in the convex case) or the ray-shooting procedure (in the non-convex case). These problems are solved continuously while the selector is moved, with new target values $\tau$ being generated according to the direction and speed of the drag. As each new point is computed, the selector positions of all other objectives are updated to the corresponding coordinates. The color highlight indicating the last move is updated as well. Selector moves are pre-computed even before the selector is actively dragged in order to support the trade-off forecast.

\vspace{10pt}

\noindent \textbf{Restriction:} 
The restrictor is used to impose a bound on its associated objective. For the convex navigation LP from Definition \ref{def:convex_navigation_lp} this corresponds to updating the objectives's entry in the bounds vector $b$. Thus, restriction influences the outcome of any subsequent selection by changing the set of feasible new points. The immediate effect of any restrictor move is a change in the implicit bounds. The implicit bound $y^I_i$ of an objective $i$ is the best value that can be achieved for this objective with the current restrictions in place. In the convex setting and for a minimization objective, the implicit bound is the solution of the following LP: 

\sloppy \begin{definition}[Convex implicit bound LP]
\label{def:convex_implicit_bounds_lp}
\begin{subequations}\label{eq:restrictionLP}
\begin{align}
y_i^{I}(b) := \min_{v \in \mathbb{R}^m} \quad & (Y\!v)_i \label{eq:restrictionLP:a} \\
\text{s.t.} \quad
  & Y\!v \le b, \label{eq:restrictionLP:b} \\
  & \sum_{l=1}^m v_l = 1, \label{eq:restrictionLP:c} \\
  & v \ge 0, \label{eq:restrictionLP:d}
\end{align}
\end{subequations}
\end{definition}
\noindent 
where the objective \eqref{eq:restrictionLP:a} demands that the $i$-th coordinate of $Y\!v^*$ be minimal for an optimal $v^*$, while Constraint \eqref{eq:restrictionLP:b} imposes the bounds defined by the restrictor positions, and Constraints \eqref{eq:restrictionLP:c} and \eqref{eq:restrictionLP:d} define $v$ as convex coefficients. When the restrictor for the $j$-th objective is dragged, the problem from Definition \ref{def:convex_implicit_bounds_lp} must be solved for all objectives $i \neq j$ in order to update the corresponding implicit bounds. As the LP is very small, this can be accomplished in real-time. With each update of the implicit bounds, the slider tracks are grayed out accordingly, and any selector move is prevented from crossing into the grayed-out area.

\section{Applications}

We illustrate the usefulness of the \ac{MOO} algorithms in two applications: radiotherapy planning for cancer treatment, and distillation optimization in chemical process engineering. In both fields, ITWM has been pivotal in rethinking old planning approaches. Multi-objective reasoning and modeling have now become widely established practices in both radiotherapy treatment planning and chemical process design.

\subsection{Radiotherapy planning: a prostate case}
\label{sec:radio_therapy}
Radiotherapy is a cornerstone of modern oncological care, with approximately every second cancer patient receiving radiation treatment at some point during their disease. In prostate cancer — one of the most prevalent malignancies in men worldwide — it represents a primary treatment modality for localized and locally advanced disease, aiming to eradicate tumor cells and achieve long-term disease control comparable to surgery. However, the anatomical proximity of critical structures such as the rectum, bladder, and urethra means that treatment carries significant risks, including urinary, gastrointestinal, and sexual side effects. This tension between tumor control and toxicity is not unique to radiotherapy, but reflects a universal principle of medical treatment planning: higher doses improve disease control, yet inevitably increase the risk of unwanted side effects. Not surprisingly, optimizing a radiation treatment plan therefore cannot be reduced to a single objective — it is fundamentally a multi-objective optimization problem.

Since 1999, ITWM has conducted a continuous series of industrial and publicly funded projects in radiotherapy planning, and has been actively contributing to academic research in mathematical, and medical physics communities alike, starting with \cite{KueHamBort2001}. We have had collaborations with major commercial vendors, including Siemens Healthineers, RaySearch Laboratories, and Varian Medical Systems, as well as with leading academic and clinical institutions such as Harvard Medical School, Massachusetts General Hospital, the German Cancer Research Center (DKFZ), the LMU University Hospital in Munich, OncoRay, the Center for Radiation Research in Oncology in Dresden, and numerous other research organizations worldwide. Our award-winning Pareto navigation technique is now implemented in clinical treatment planning systems and is installed in many hospitals across the globe.

We demonstrate the application of the multi-objective techniques from the previous chapters to a prostate case from an openly available dataset \cite{10.1186/2047-217X-3-37}. Using the open-source dose calculation toolkit MatRad \cite{matRad2017}, we configure a treatment setup of 9 radiation beams. MatRad provides a linear dose mapping $ d(x) $, which computes the dose (in Gray, Gy) deposited in each volumetric element of the patient's body as a function of the delivered beam energies $ x $. For a given anatomical structure, such as the prostate, the corresponding dose values are denoted by $\{ d_i(x): i \in \text{prostate} \} $. Using rather large voxels of 5mm side lenght, MatRad calculated about 150,000 voxels in the patient body, and $ x $ has 3,187 entries. Objectives are formulated in accordance with clinical guidelines from \cite{https://doi.org/10.1002/pro6.1129}, yielding the \ac{MOO} model given in Table \ref{tab:mco_formulation_prostate}. Note that $ f_4 $ and $ f_5 $ of the objectives, and the constraints pertaining to the ``volume-at-dose'' VXX Gy are not convex. Therefore, we must expect that polyhedral sandwiching alone will not be sufficient to approximate the Pareto front of efficient therapy plans, as the Pareto front might have a nonconvex shape.

\begin{table}[htbp]
\centering
\begin{tabular}{ll}
\hline 
\textbf{Equation} & \textbf{Description} \\
\hline
\multicolumn{2}{l}{\textit{Objectives}} \\
\hline
$\min \; f_1(\mathbf{x}) = \sum_{i \in \text{prostate}} (d_i-80)^2$ 
  & Minimize the squared dose deviation from 80 Gy within \\
  & the target volume to encourage dose homogeneity across \\
  & the tumor. \\[6pt]
$\min \; f_2(\mathbf{x}) = \sum_{i \in \text{rectum}} d_i^2 $ 
  & Minimize the total dose in the rectum, penalizing larger\\
  & dose values more. \\
$\min \; f_3(\mathbf{x}) = \sum_{i \in \text{bladder}} d_i^2 $ 
  & Minimize the total dose in the rectum, penalizing larger\\
  & dose values more. \\
$\max \; f_4(\mathbf{x}) = D5\% \text{ (prostate)} $ 
  & Maximize the 5-th percentile of the dose in the prostate. \\
  & The intent is to get as high a dose in 95\% of the tumor. \\
$\max \; f_5(\mathbf{x}) = D5\% \text{ (lymph)} $ 
  & Maximize the 5-th percentile of the dose in the \\
  & surrounding lymph nodes. The intent is to get as high a \\
  & dose in 95\% of this volume. \\
\hline
\multicolumn{2}{l}{\textit{Constraints}} \\
\hline
$ \sum_{i \in \text{prostate}} (80 - d_i)_+^2 \leq 5 $ 
  & Limit the under-dosage for the prostate volume (a value of\\
  & 5 was determined experimentally to produce acceptable\\
  & dose distributions). \\[6pt]
$ \sum_{i \in \text{prostate}} (d_i-80)_+^2 \leq 5 $ 
  & Limit the over-dosage for the prostate volume (a value of\\
  & 5 was determined experimentally to produce acceptable\\
  & dose distributions). \\[6pt]
$ \sum_{i \in \text{lymph}} (68 - d_i)_+^2 \leq 10 $ 
  & Limit the under-dosage for the lymph nodes. \\[6pt]
$ \sum_{i \in \text{prostate}} (d_i-80)_+^2 \leq 10 $ 
  & Limit the over-dosage for the nodes. \\[6pt]
$ \sum_{i \in \text{body}} (d_i-40)_+^2 \leq 10 $ 
  & Limit high dose in unclassified tissue. \\[6pt]
$ \text{rectum V70 Gy} \leq 30\% $ 
  & V70 is the volume of an organ receiving 70 Gy or more.\\
  & Clinical goal from \cite{https://doi.org/10.1002/pro6.1129}. \\[6pt]
$ \text{rectum V50 Gy} \leq 50\% $ 
  & V50 is the volume of an organ receiving 50 Gy or more.\\
  & Clinical goal from \cite{https://doi.org/10.1002/pro6.1129}. \\[6pt]
$ \text{bladder V70 Gy} \leq 30\% $ 
  & Clinical goal from \cite{https://doi.org/10.1002/pro6.1129}. \\[6pt]
$ \text{bladder V55 Gy} \leq 50\% $ 
  & Clinical goal from \cite{https://doi.org/10.1002/pro6.1129}. \\[6pt]
$ \text{left femur V50 Gy} \leq 5\% $ 
  & Clinical goal from \cite{https://doi.org/10.1002/pro6.1129}. \\[6pt]
$ \text{right femur V50 Gy} \leq 5\% $ 
  & Clinical goal from \cite{https://doi.org/10.1002/pro6.1129}. \\[6pt]
$x_k \geq 0 \quad \forall k$
  & Non-negativity constraint on the beam intensities $x_k$, \\
  & as negative fluence values are physically not realizable. \\
\hline
\end{tabular}
\caption{\ac{MOO} problem formulation used for radiation treatment planning. Note: $ (\cdot)_+ := \max(0, \cdot) $}
\label{tab:mco_formulation_prostate}
\end{table}

All evaluation functions were programmed in python, and the callable C interface to the KNITRO nonlinear optimization solver v15 by Artelys \cite{ByrNocWal06} was used. The parameters for the KNITRO solver were experimentally adjusted to produce high quality solutions, but leading to very long computation times. Note that this is our research setup, and does not reflect the computation times of commercially available treatment planning systems. In clinical practice, solutions have to be ready within a few minutes at the most.

All objective function values were normalized to the interval [0,1] to avoid bias from comparing different units. For polyhedral sandwiching, we used the polyhedral gauge and set a goal of 0.1 in the normalized objective function space. For Hyperboxing, we also set the target quality to 0.1. The convex approximation took about 3 hours and 25 minutes and resulted in 29 solutions with an achieved polyhedral gauge of 0.09. The computation time was spent almost exclusively by the KNITRO solver, optimizing the weighted sum scalarizations. Applying the hybrid approximation strategy from Section \ref{sec:hybrid_approx}, the points making up the convex approximation were used to initialize the Hyperboxing algorithm. Using just these weighted-sum solutions, the Hyperboxing algorithm was ``warm-started'' with an achieved quality of 0.52 in normalized space. Adding only two more points in about 20 minutes, brought the quality down below 0.1.

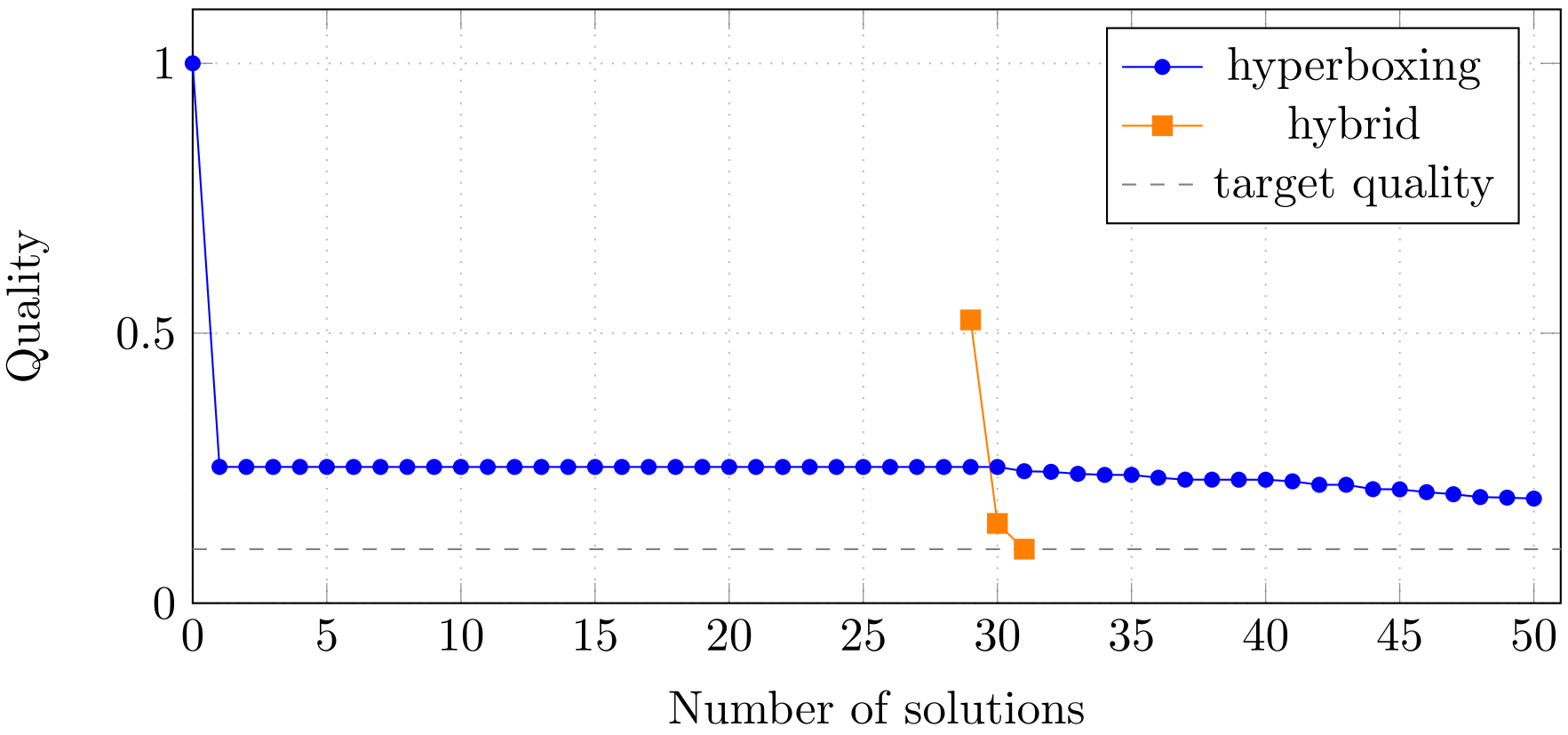
\begin{figure}[h]
\centering
{\begin{tikzpicture}
\begin{axis}[
    xlabel={Number of solutions},
    ylabel={Quality},
    legend pos=north east,
    grid=both,
    grid style={dotted, gray!50},
    width=0.9\textwidth,
    height=6cm,
    xmin=0, xmax=51,
    ymin=0,
]

\addplot[blue, mark=*, mark size=1.5pt]
    coordinates {(0,1.000000) (1,0.252351) (2,0.252351) (3,0.252351) (4,0.252351) (5,0.252351) (6,0.252292) (7,0.252292) (8,0.252292) (9,0.252292) (10,0.252292) (11,0.252292) (12,0.252292) (13,0.252292) (14,0.252292) (15,0.252292) (16,0.252292) (17,0.252292) (18,0.252292) (19,0.252292) (20,0.252292) (21,0.252292) (22,0.252283) (23,0.252283) (24,0.252283) (25,0.252283) (26,0.252283) (27,0.252283) (28,0.252282) (29,0.252282) (30,0.252282) (31,0.244386) (32,0.243241) (33,0.239534) (34,0.237579) (35,0.237579) (36,0.232344) (37,0.228767) (38,0.228767) (39,0.228655) (40,0.228655) (41,0.225642) (42,0.219253) (43,0.219253) (44,0.211137) (45,0.210834) (46,0.205582) (47,0.201712) (48,0.196524) (49,0.195467) (50,0.193680)};
\addlegendentry{hyperboxing}

\addplot[orange, mark=square*, mark size=2pt]
    coordinates {(29,0.524660) (30,0.147601) (31,0.100000)};
\addlegendentry{hybrid}

\addplot[gray, dashed, domain=0:51]
    {0.1};
\addlegendentry{target quality}

\end{axis}
\end{tikzpicture}}
\caption{Approximation quality vs.\ number of solutions. Quality progression for the hybrid approximation versus Hyperboxing alone. Hybrid approximation started the Hyperboxing phase with 29 points from polyhedral sandwiching.}\label{fig:hyperboxingVsHybridProstateCase}
\label{fig:quality}
\end{figure}

In constrast, the whole approximation was run using only Hyperboxing. The initial box was determined by solving 5 single-objective optimization problems, minimizing only $ f_i $ in the $i$-th iteration. This is the same bounding box as the one Hyperboxing was initialized with by the hybrid approach, only with just the 5 initial solutions (compared to the 29 solutions in the hybrid approach). Again, the objectives were normalized, so the initial quality score of the Hyperboxing was 1. After adding the first Pascoletti-Serafini solution, the quality dropped to 0.25. However, after 50 solutions (and over 7 hours of computation time), the Hyperboxing quality was still only at 0.19. Figure \ref{fig:hyperboxingVsHybridProstateCase} illustrates this difference.

This demonstrates that for nonconvex multi-objective optimization problems, starting with a convex approximation can lead to good approximations of the Pareto front much faster. The reason is likely that the Pareto front is convex almost everywhere, except for small gaps, which the hybrid approach identifies quickly. 

\begin{figure}[htbp]
    \centering
    \includegraphics[width=0.75\linewidth]{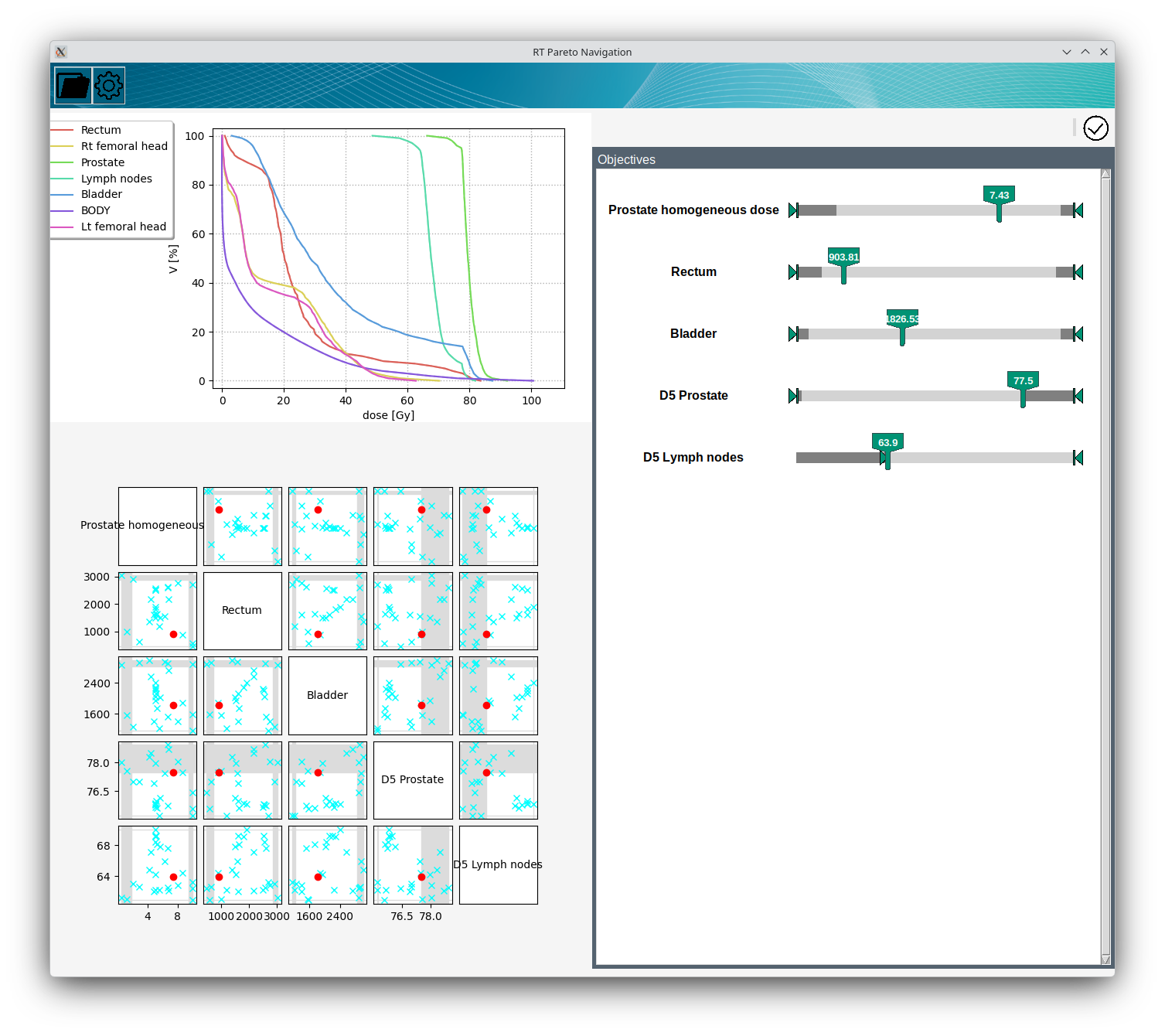}
    \caption{Nonconvex navigation with a good compromise for the Prostate case.}
    \label{fig:prostate_good_compromise}
\end{figure}

Figure \ref{fig:prostate_good_compromise} shows a prototype implementation of the nonconvex Pareto navigation. To the right are the sliders to manipulate the current solution. To the top left, a dose-volume histogram (DVH) for the currently selected solution is shown, in which the integrated dose distributions for each planning volume is depicted. To the bottom left, we see the pair-wise projections of the Pareto points in the objective space. The red point in the projections shows the current slider positions. A clinical version would also show slices of the 3D dose overlayed on a CT image.

\begin{figure}[htbp]
    \begin{subfigure}[t]{0.45\textwidth}
      \includegraphics[width=\linewidth]{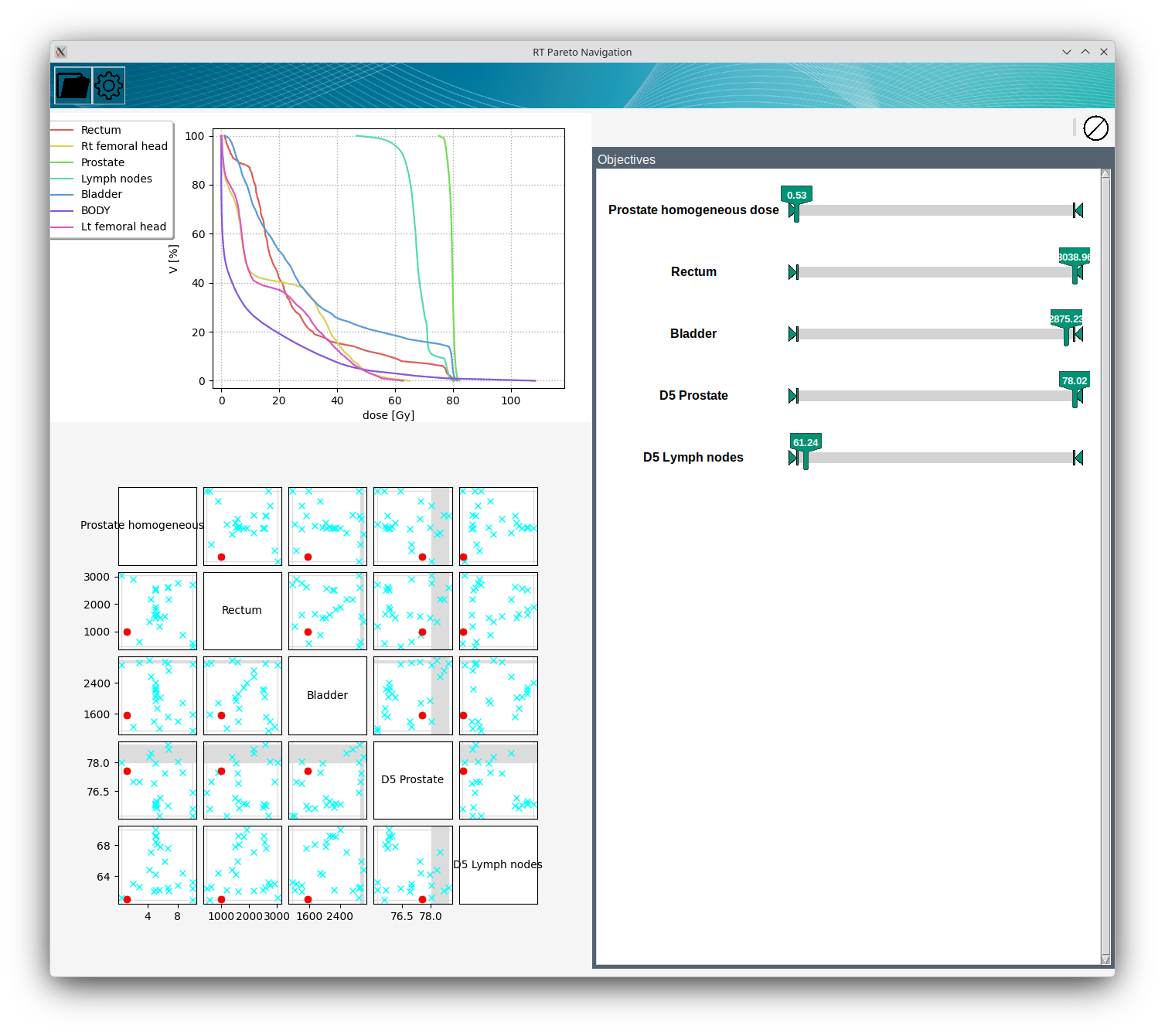}
        \caption{Best treatment plan for prostate dose.}
    \end{subfigure}
    \hfill
	\begin{subfigure}[t]{0.45\textwidth}
      \includegraphics[width=\linewidth]{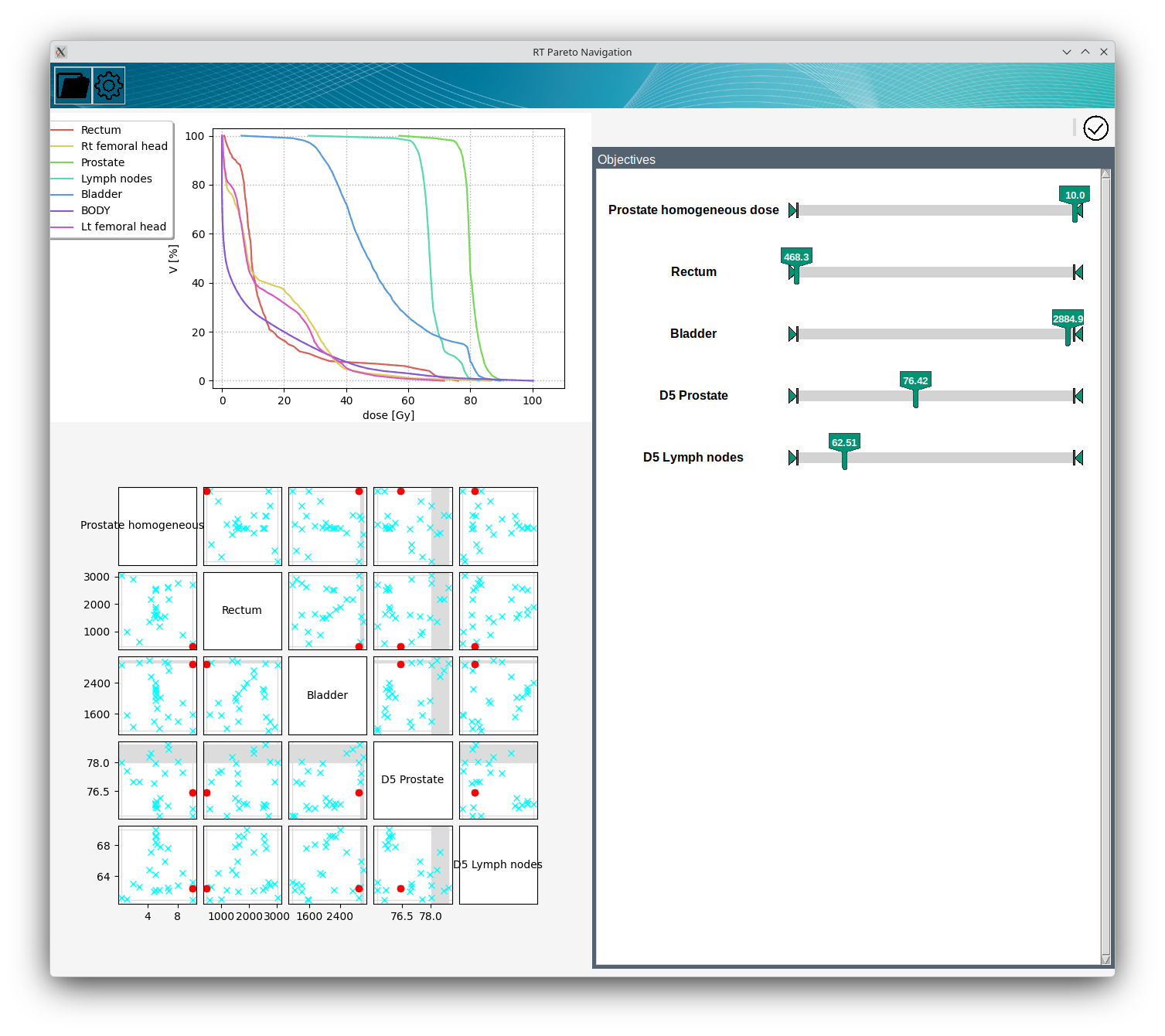}
        \caption{Best treatment plan for the rectum.}
    \end{subfigure} \\
    \begin{subfigure}[t]{0.45\textwidth}
      \includegraphics[width=\linewidth]{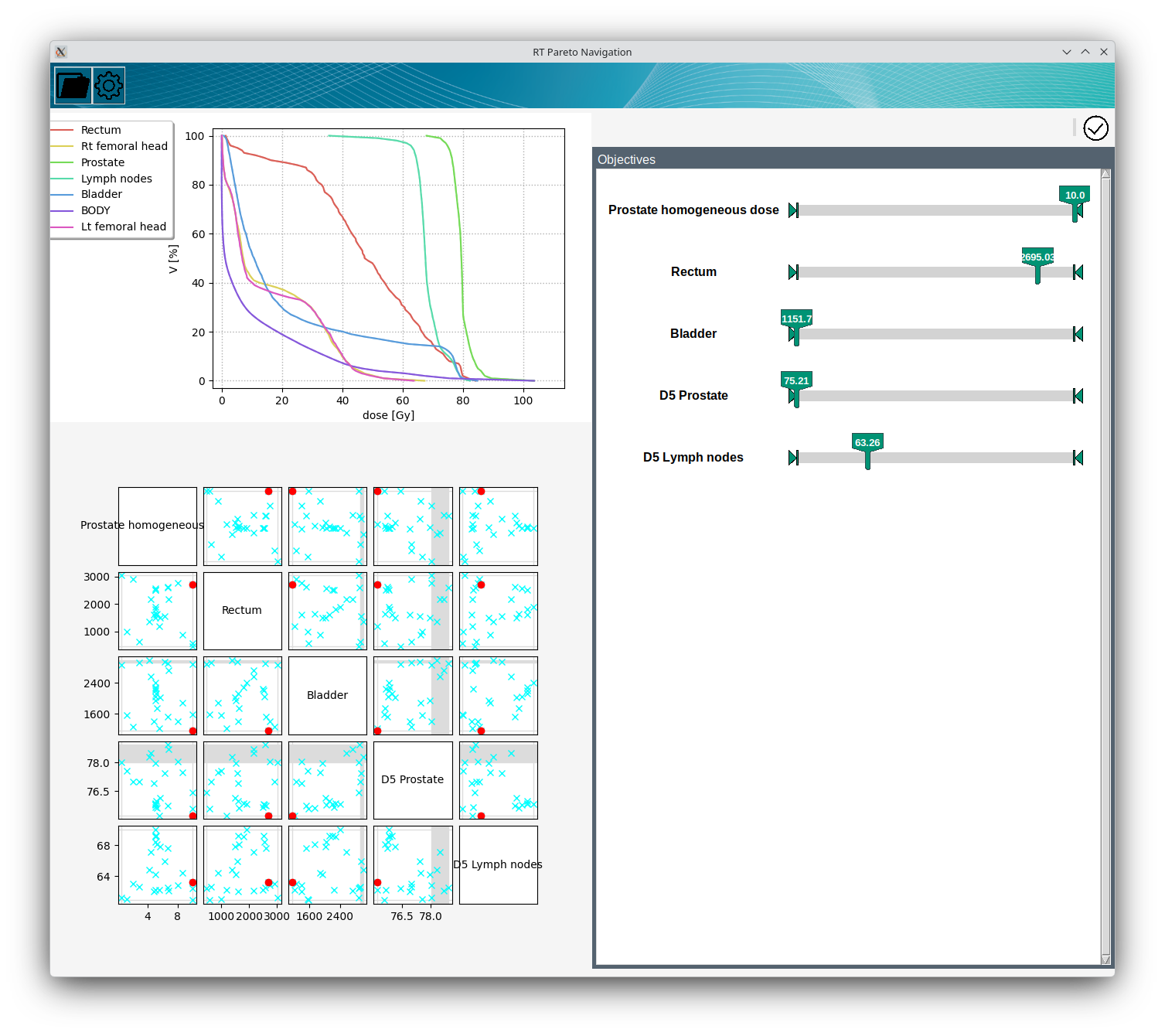}
        \caption{Best treatment plan for the bladder.}
    \end{subfigure}
    \hfill
	\begin{subfigure}[t]{0.45\textwidth}
      \includegraphics[width=\linewidth]{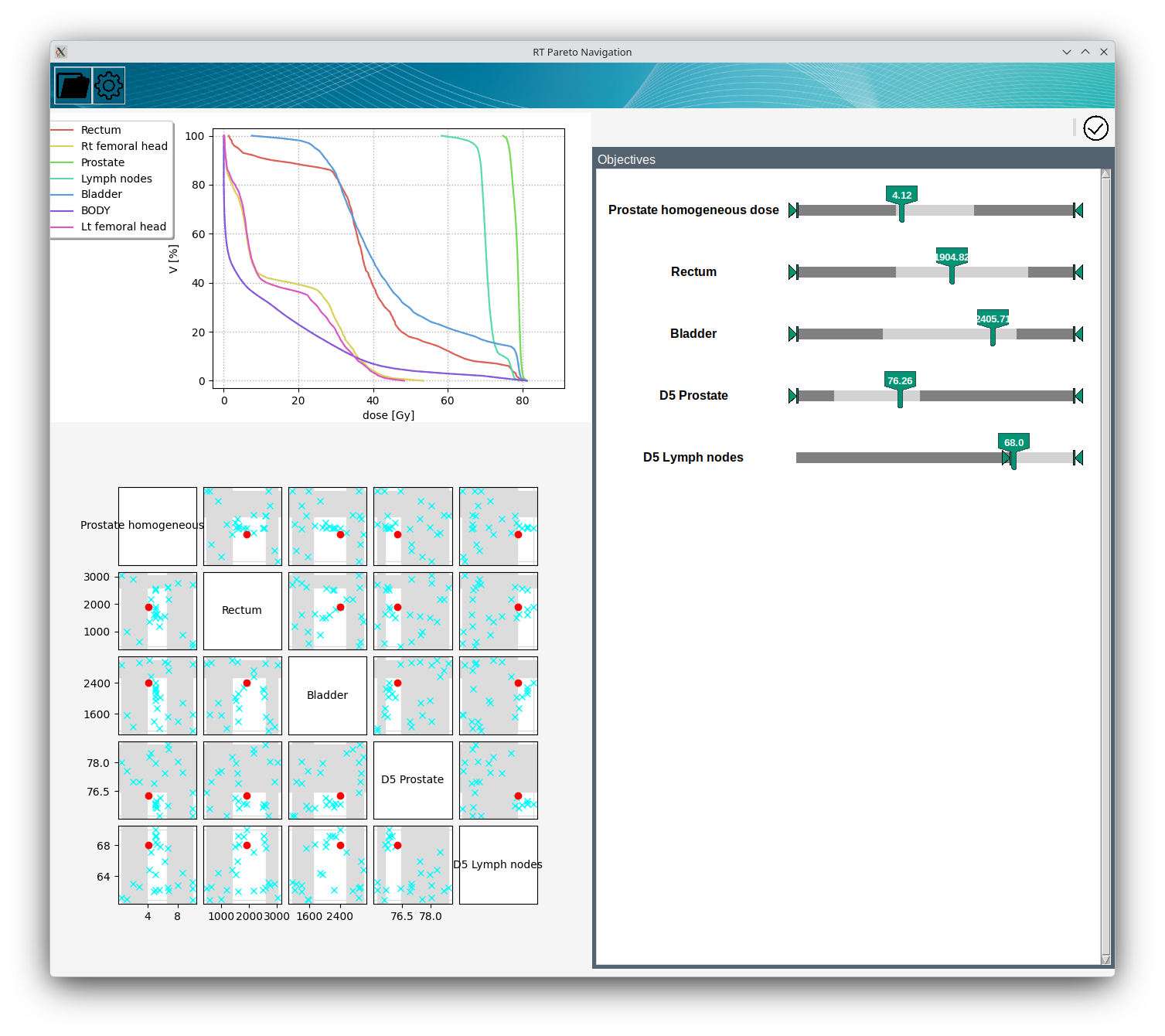}
        \caption{Enforce the D5 $\geq$ 68 Gy.}
    \end{subfigure} \\
    \begin{subfigure}[t]{0.45\textwidth}
      \includegraphics[width=\linewidth]{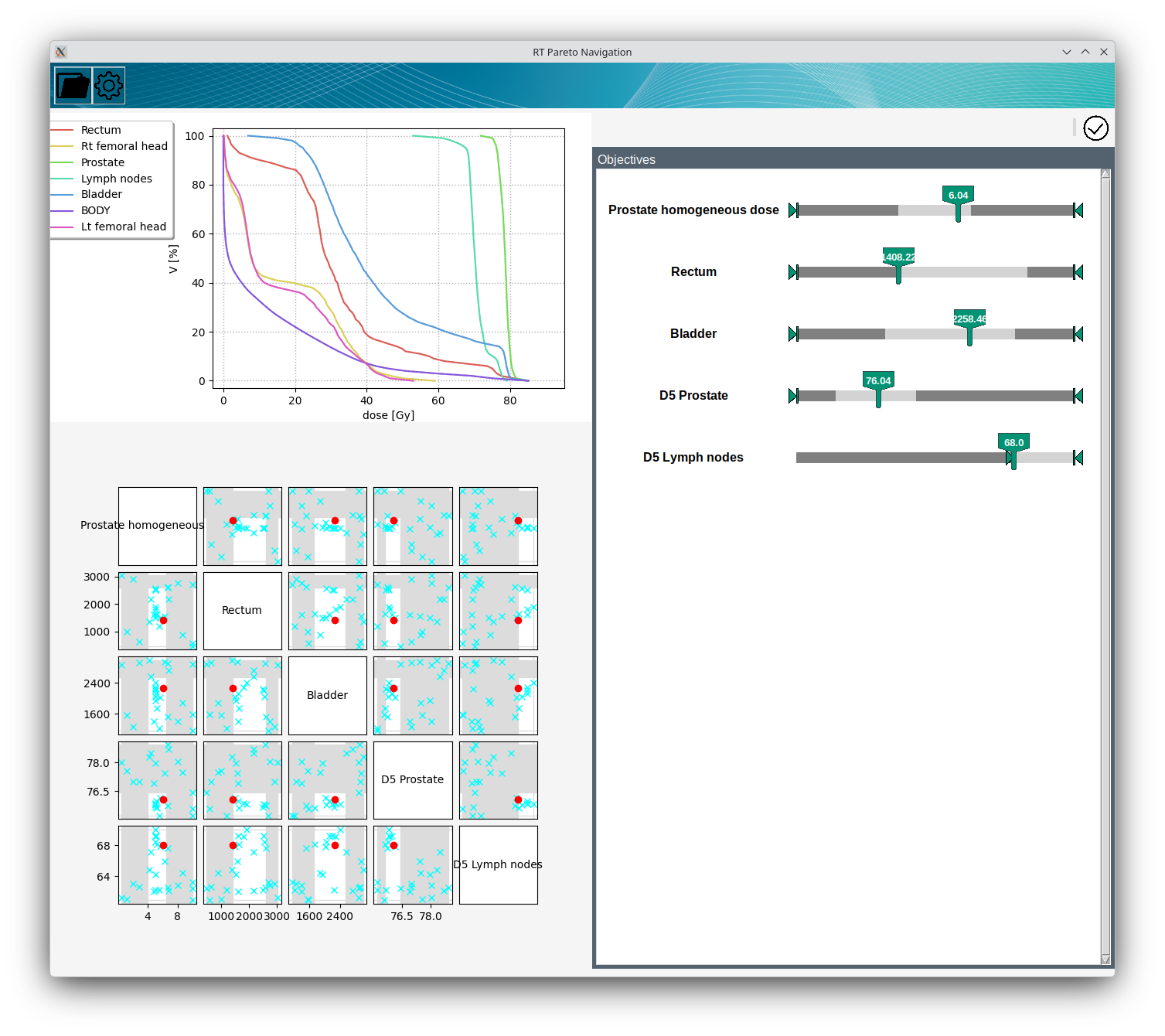}
        \caption{Best treatment plan for the rectum \\ for D5 $\geq$ 68 Gy.}
    \end{subfigure}
    \hfill
	\begin{subfigure}[t]{0.45\textwidth}
      \includegraphics[width=\linewidth]{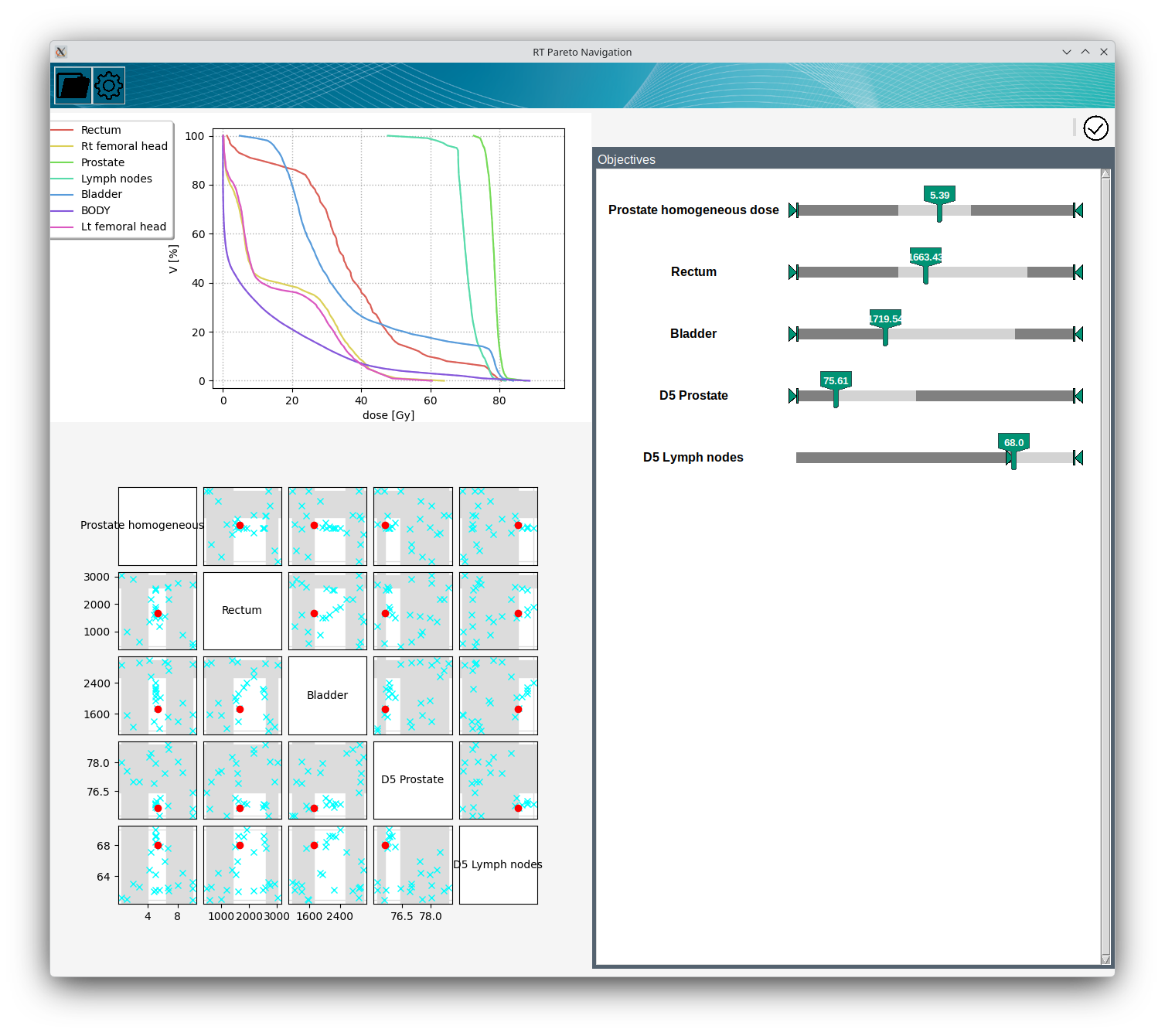}
        \caption{Best treatment plan for the bladder \\ for D5 $\geq$ 68 Gy.}
    \end{subfigure} \\
	\caption{Several Pareto navigation configurations and the resulting treatment plans.}
\label{fig:prostate_navigation_results}
\end{figure}

Figure \ref{fig:prostate_navigation_results} shows several further navigation configurations. The navigation experience is seamless: interacting with any slider instantly updates the entire display in real time, providing the decision maker with immediate visual feedback on the trade-offs implied by their preferences.

\subsection{Process design in chemical engineering: distillative separation}

Chemical process design is inherently an \ac{MOO} problem because it requires balancing multiple, often conflicting objectives that arise from technical, economic, environmental, and safety considerations \cite{MCOBASF2014, finlayson2000mathematics, bortz2014multi}. Unlike classical single‑objective formulations - where, for example, cost minimization is treated as the sole target — realistic process design must explicitly confront trade‑offs that cannot be reduced to a single scalar metric without loss of information or transparency.

From a technical perspective, chemical processes are designed to meet stringent product specifications, such as purity, yield, throughput, and product quality. Improving one of these metrics typically deteriorates another: increasing purity may require additional separation stages and higher energy demand, while higher throughput can negatively affect selectivity or controllability. These performance objectives are closely coupled through nonlinear process dynamics, recycle structures, and thermodynamic constraints, making trade‑offs unavoidable rather than incidental. As a result, there is rarely a single “optimal” design; instead, a set of Pareto‑optimal designs exists that represent different compromises among competing goals.

Economic considerations introduce further objectives that are fundamentally distinct in nature. Capital expenditures (CAPEX) and operating expenses (OPEX) respond differently to design decisions such as equipment sizing, heat integration, or operating conditions. Cost‑optimal designs often conflict with targets related to flexibility, robustness, or future expandability. Particularly in early design phases, decision makers are interested not only in minimizing expected costs but also in understanding the economic sensitivity to uncertain parameters such as feedstock composition, market demand, or energy prices. This naturally leads to multi-objective formulations that balance cost efficiency against robustness and adaptability. 

Environmental and sustainability objectives further increase the dimensionality of the optimization problem. Regulations and corporate sustainability goals require the explicit consideration of energy consumption, greenhouse gas emissions, waste generation, and resource efficiency. These objectives are typically non‑commensurate with economic metrics and cannot be reliably aggregated using fixed weighting factors. Instead, \ac{MOO} allows the explicit representation of trade‑offs between economic performance and environmental impact, enabling informed decision making rather than implicit value judgments. 

Finally, chemical process design is characterized by structural and operational decisions on different time scales. Design variables fixed at the investment stage interact with operational variables that may adapt over time, especially under uncertainty \cite{Bortz2017Uncertainties, Schwientek2026Robust}. Incorporating such hierarchical decision structures leads to \ac{MOO} problems that are bilevel or multilevel in nature, where trade‑offs between performance, flexibility, and risk must be explored systematically rather than optimized away prematurely.

\begin{figure}[htbp]
    \centering
    \includegraphics[width=0.3\linewidth]{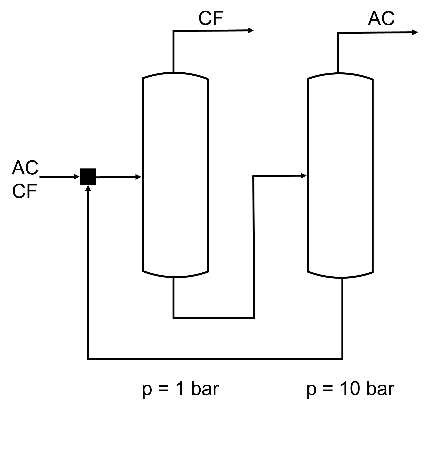}
    \includegraphics[width=0.4\linewidth]{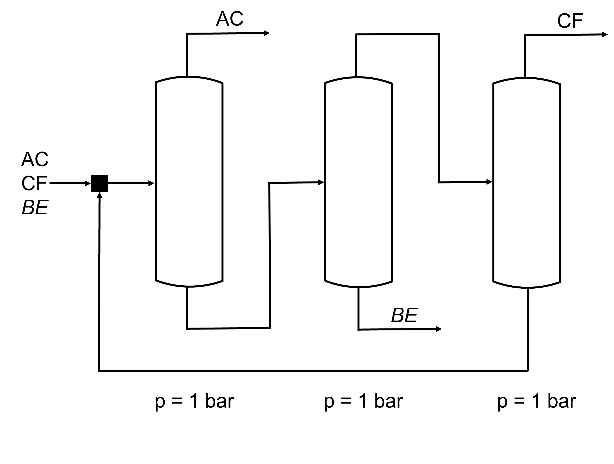}
    \caption{Flowsheets for pressure swing (left) and entrainer distillations (right) to separate the azeotropic mixture Choroform and Actone.}
    \label{fig:flowsheets}
\end{figure}

Thus, thinking in the \ac{MOO} sense can be seen as a jackknife when it comes to chemical process optimization \cite{bookMiB2022}. For an exemplary illustration, in the following, two alternatives to thermally separate a binary azeotropic mixture (example: separation of Chloroform and Acetone) are compared on a bicriteria footing. The first alternative is a pressure-swing-distillation, the second an entrainer distillation using benzene. The two alternatives are sketched in Figure \ref{fig:flowsheets}.

In order to compare the two alternatives, equal flowrates of the feed streams with 1250 kg/h are used, where Chloroform has a mass fraction of 0.86 g/g, the rest is Acetone. Furthermore, equal purity constraints of $0.982$ mol/mol are introduced. 

\begin{figure}[htbp]
    \centering
    \includegraphics[width=0.8\linewidth]{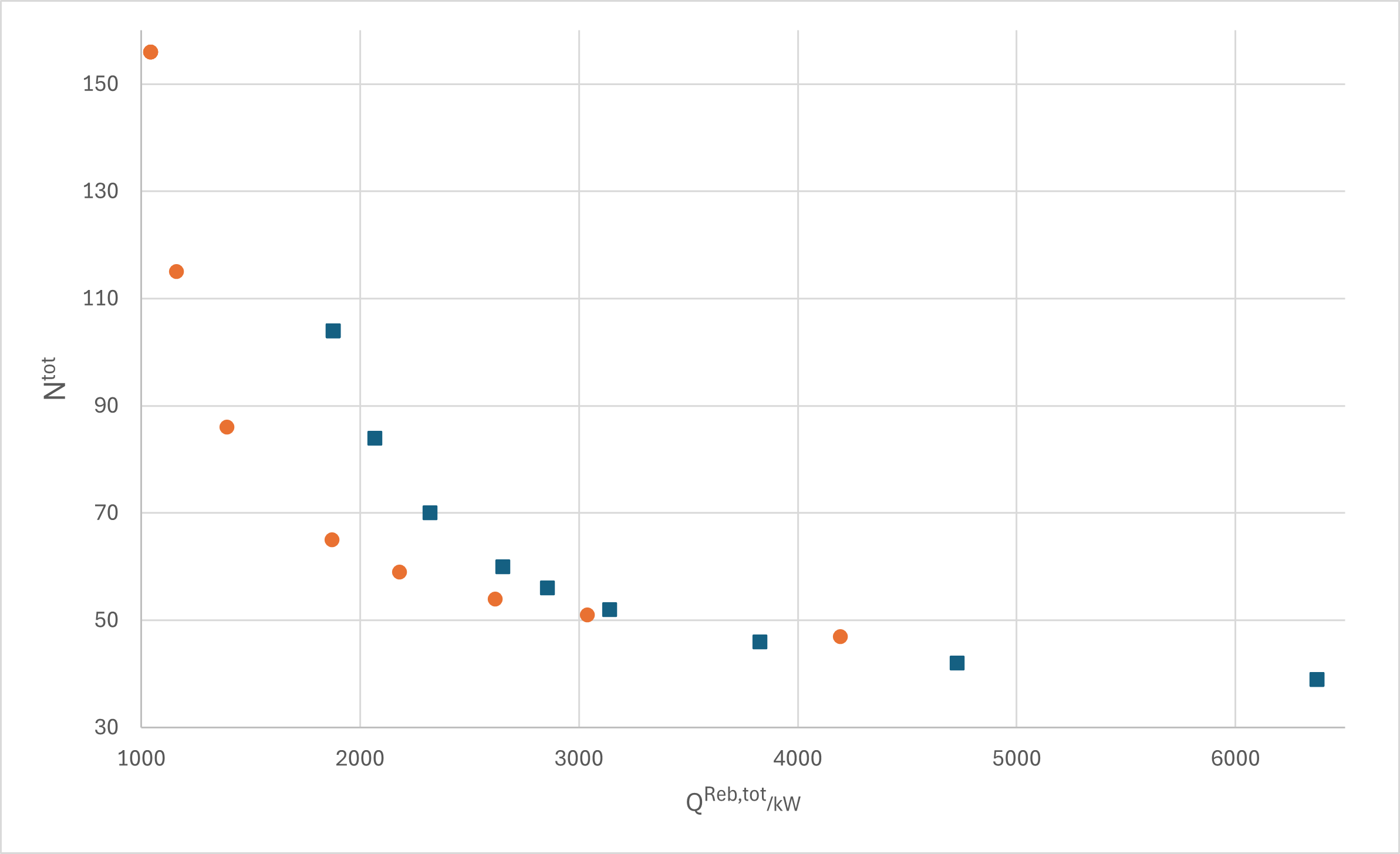}
    \caption{$NQ$-curves for the two flowsheets from Figure \ref{fig:flowsheets}. Squares show the pressure swing distillation, circles show the entrainer distillation.}
    \label{fig:NQcurves}
\end{figure}

The two variants are modeled in BASF's inhouse flowsheet simulator CHEMASIM, a fully equation-oriented steady-state flow sheet simulator which was devel-oped and is maintained by BASF SE \cite{hegner1985chemasim}. In a longstanding cooperation, BASF and ITWM implemented \ac{MOO} functionality \cite{MCOBASF2014, MCO_Nav_2014} that, among others, allows Pareto approximation and navigation as described above. In this case, the Pareto fronts were approximated separately from another for illustration purposes. In practice, many calculations could be avoided by approximating the combined Pareto front, given by the lower envelope of all points shown in Figure \ref{fig:NQcurves} by using the techniques we introduced in \cite{lammel2024patch}.

To compare the two variants with respect to CAPEX and OPEX, the total number of equilibrium stages $N$, closely related to CAPEX, and the heating duty $Q$, directly correlated with OPEX, are chosen as objectives to be minimized. The Hybrid approximation was run with a goal for polyhedral sandwiching of 0.01 and a target quality for hyberboxing of 0.1. The result is shown in Figure \ref{fig:NQcurves}. For both variants the approximation consists of 12 convex points. Hyperboxing did not produce any nonconvex points since the target quality was already fulfilled by the convex points.

There is a crossover of the fronts: If small heating duties are preferred, the entrainer distillation turns out to be more favorable, due to the smaller flowrate in the recycle. However, if the focus is rather on small $N$, the pressure swing distillation is preferable, since it consists of only two distillation columns. \ac{MOO} allows the \ac{DM} to pinpoint the crossover. 

\begin{figure}[htbp]
\centering
{\input{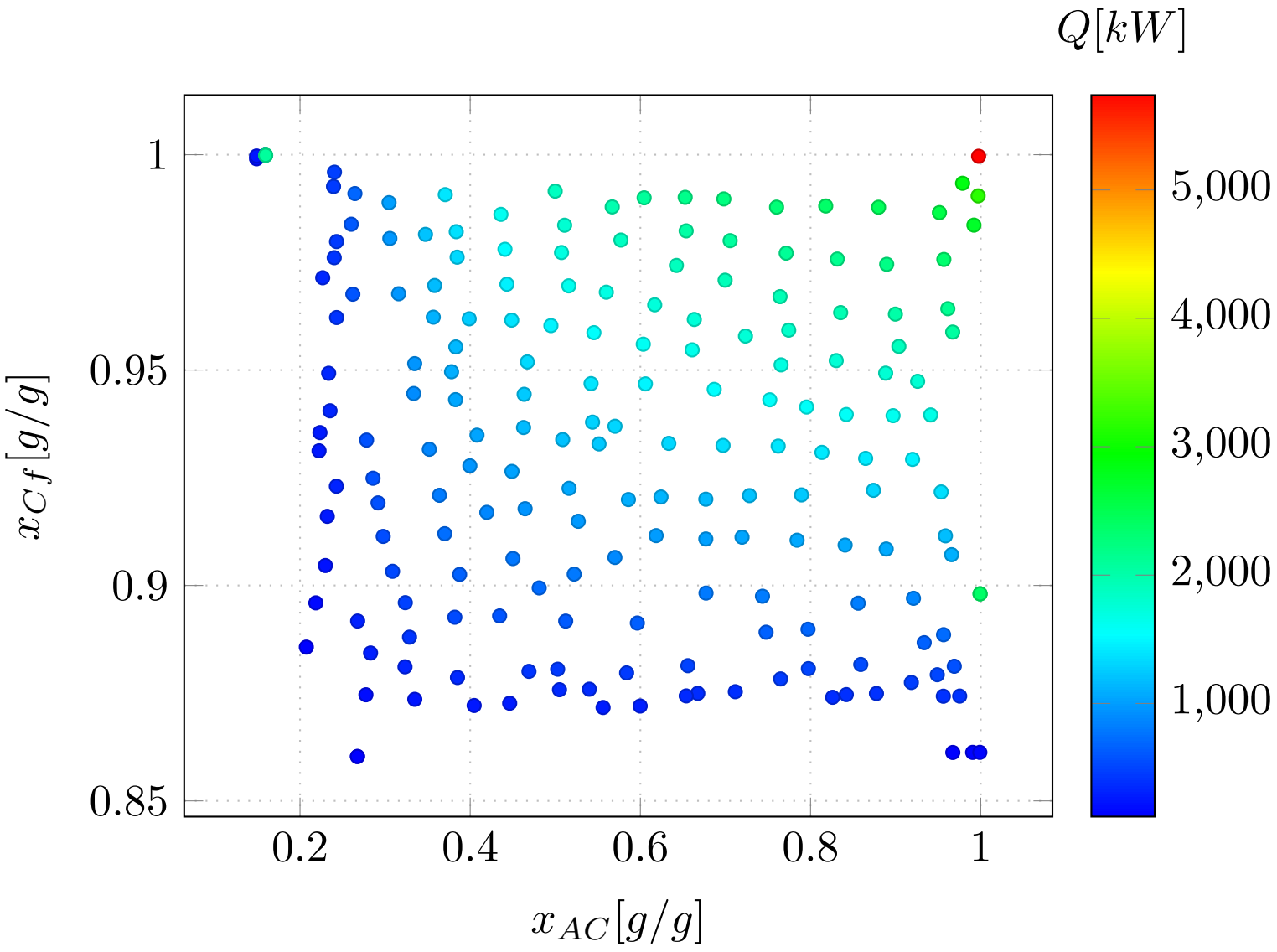}}
\caption{Pareto front for the pressure swing distillation problem. The product purities for Acetone and Chloroforme are shown on the x and y axes, and the heat duty is given as a color map. It can be seen that a higher concentration in both product purities requires substantial more heat duty.}\label{fig:fullApproxClAc2p}
\label{fig:ClAc2P_full_approx}
\end{figure}

Let us now take a closer look at the pressure swing distillation and fix $N$ (each column is supposed to contain 28 stages, with the feed stage in the middle). We want to maximize the purities of the two products in the respective streams, and, as a third objective, to minimize the heat duty $Q$. This \ac{MOO} problem was solved with the hybrid approximation. For polyhedral sandwiching a goal of 0.01 was used while the target quality for Hyberboxing was 0.1. The convex approximation contains 11 solutions with a resulting quality of 0.0098. Hyperboxing added 176 solutions to reach the target quality. Figure \ref{fig:ClAc2P_full_approx} shows the approximated points.

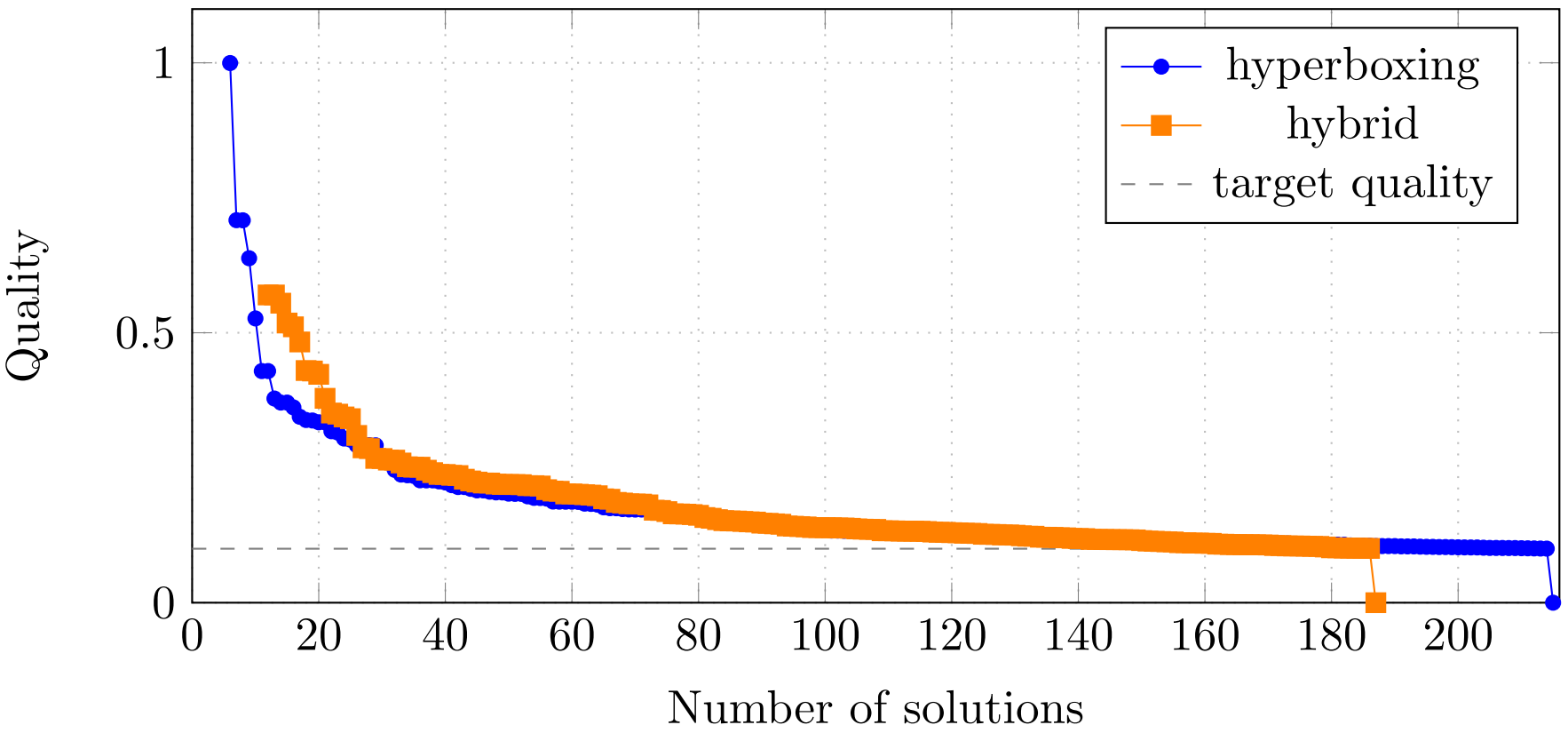
\begin{figure}[htbp]
\centering
{\begin{tikzpicture}
\begin{axis}[
    xlabel={Number of solutions},
    ylabel={Quality},
    legend pos=north east,
    grid=both,
    grid style={dotted, gray!50},
    width=0.9\textwidth,
    height=6cm,
    xmin=0, xmax=216,
    ymin=0,
]

\addplot[blue, mark=*, mark size=1.5pt]
    coordinates {(6,0.999606540607181) (7,0.708505540277806) (8,0.708305183322714) (9,0.638061782470956) (10,0.526522769990495) (11,0.429047579842881) (12,0.429047579842881) (13,0.378144081790568) (14,0.370687156904384) (15,0.370687156904384) (16,0.361747067587822) (17,0.344396026924713) (18,0.3384024424732) (19,0.337474646578882) (20,0.334183536167045) (21,0.333993311656236) (22,0.31759629745349) (23,0.31522698434888) (24,0.30406847081472) (25,0.302092155027498) (26,0.291838196516733) (27,0.291838196516733) (28,0.291838196516733) (29,0.291503666736064) (30,0.269322394781208) (31,0.267362243247122) (32,0.246118193250412) (33,0.237332055699686) (34,0.236080384381083) (35,0.234892743241945) (36,0.226725866753117) (37,0.226556393232406) (38,0.226556393232406) (39,0.224700571038975) (40,0.222724255251753) (41,0.21769313932841) (42,0.214248477425435) (43,0.214248477425435) (44,0.210956758851737) (45,0.208011312391355) (46,0.208011312391355) (47,0.205631837646122) (48,0.204313359657196) (49,0.204215004105087) (50,0.201997876433119) (51,0.201572546394612) (52,0.201572546394612) (53,0.196994035668638) (54,0.194220780555356) (55,0.193939700663292) (56,0.192872618250575) (57,0.187398712405597) (58,0.187161260603903) (59,0.187060912525352) (60,0.187060912525352) (61,0.186674171764468) (62,0.183518600322711) (63,0.183008096098322) (64,0.181782682247992) (65,0.176686166528956) (66,0.175087776513645) (67,0.1749667906311) (68,0.173374677855726) (69,0.172761730241556) (70,0.172512244144446) (71,0.172512244144446) (72,0.172055273511678) (73,0.169749894405039) (74,0.169408759194785) (75,0.168681194496603) (76,0.167886247079153) (77,0.166809699478539) (78,0.16640802901615) (79,0.162561642968795) (80,0.158995558770713) (81,0.15833670154212) (82,0.157919763733615) (83,0.157634489431405) (84,0.157319922014355) (85,0.155691964330891) (86,0.154215873648113) (87,0.152994017575974) (88,0.152314530546502) (89,0.147974433497169) (90,0.143587345154244) (91,0.142614262671851) (92,0.142562329504956) (93,0.142562329504956) (94,0.142423993907937) (95,0.142398150491594) (96,0.14093706311033) (97,0.14093706311033) (98,0.140447867993254) (99,0.140157397996592) (100,0.137009425422729) (101,0.133615309097183) (102,0.133536062079668) (103,0.13311795259773) (104,0.132818154062463) (105,0.132666147631395) (106,0.132571382665796) (107,0.132552971943807) (108,0.132104839528035) (109,0.131306740573164) (110,0.131120598774101) (111,0.131072908310772) (112,0.131072908310772) (113,0.130856673236771) (114,0.130856673236771) (115,0.130819476513354) (116,0.130658394525598) (117,0.130045311914979) (118,0.129867069474924) (119,0.128596844904627) (120,0.127998619716945) (121,0.127799993439558) (122,0.127743229520392) (123,0.127691625539436) (124,0.127691625539436) (125,0.12646598207175) (126,0.12608315905297) (127,0.125757007200921) (128,0.125097758903382) (129,0.124913493151665) (130,0.124913493151665) (131,0.124844726874027) (132,0.124181511758801) (133,0.12353550740924) (134,0.123444398497098) (135,0.123239200854032) (136,0.122099187253689) (137,0.120972588647983) (138,0.120355540355197) (139,0.120193368703664) (140,0.120173044276267) (141,0.120173044276267) (142,0.119612337953526) (143,0.119542637049949) (144,0.118503323259681) (145,0.118339384896193) (146,0.118316529036546) (147,0.117379274839481) (148,0.116205317061914) (149,0.115902403169839) (150,0.115902403169839) (151,0.115636393868782) (152,0.114907527597233) (153,0.114574458576383) (154,0.11406205964363) (155,0.11406205964363) (156,0.113990431339367) (157,0.113210178582509) (158,0.112884111398733) (159,0.112843182755872) (160,0.111940639455848) (161,0.111904127374762) (162,0.111539468413186) (163,0.111496745780514) (164,0.111411348639345) (165,0.111269056404483) (166,0.111179486204204) (167,0.110775030150562) (168,0.110743447948446) (169,0.110429608858168) (170,0.110375522087391) (171,0.109836644401033) (172,0.109791170109754) (173,0.109717183582001) (174,0.109219536776924) (175,0.108523994982873) (176,0.107985066413353) (177,0.107793508401392) (178,0.107667678470365) (179,0.107614802241508) (180,0.107569062134418) (181,0.107497584910539) (182,0.107360716420909) (183,0.106130713810843) (184,0.105696338584158) (185,0.105696338584158) (186,0.105552112392079) (187,0.10496227793074) (188,0.104855654379605) (189,0.104855654379605) (190,0.104834281664303) (191,0.104342254297062) (192,0.104270225497143) (193,0.104260104587483) (194,0.103824930281817) (195,0.103555118104296) (196,0.103421973429999) (197,0.103094719503728) (198,0.103068966437106) (199,0.102854719136793) (200,0.102637121413732) (201,0.102444022120473) (202,0.102352167522429) (203,0.102352167522429) (204,0.101851635433355) (205,0.101425507724069) (206,0.101411391178107) (207,0.101328731382138) (208,0.101211490190342) (209,0.101211490190342) (210,0.100932626868136) (211,0.100774801499537) (212,0.100534927195265) (213,0.10030537296363) (214,0.100162033343046) (215,0)};
\addlegendentry{hyperboxing}

\addplot[orange, mark=square*, mark size=2pt]
    coordinates {(12,0.570014030750768) (13,0.569958109253643) (14,0.554800135006564) (15,0.518032277742292) (16,0.5110378969304) (17,0.482953748258126) (18,0.430041890746357) (19,0.429180386360624) (20,0.423009177904104) (21,0.378574535582441) (22,0.351340575181824) (23,0.349250029471733) (24,0.344062314427831) (25,0.34087714897613) (26,0.309821800203411) (27,0.286813884062803) (28,0.285399317472803) (29,0.267249148311161) (30,0.267049368353151) (31,0.264093771191756) (32,0.264093771191756) (33,0.258744216613633) (34,0.251786449515483) (35,0.250982909389141) (36,0.250982909389141) (37,0.245402702510973) (38,0.240879142691551) (39,0.237555143287054) (40,0.237536348278646) (41,0.235973267430586) (42,0.235478993530411) (43,0.228726818624581) (44,0.225524372728772) (45,0.223435995334494) (46,0.221685953464459) (47,0.221685953464459) (48,0.219699628884846) (49,0.219002773805341) (50,0.21885997706637) (51,0.21885997706637) (52,0.218617534071819) (53,0.216797646209966) (54,0.216797646209966) (55,0.216138374665784) (56,0.209354736917856) (57,0.20678052465295) (58,0.206369176327118) (59,0.201420161123291) (60,0.201420161123291) (61,0.200826325152851) (62,0.200006369404069) (63,0.199303526985177) (64,0.198136582883331) (65,0.19243980515864) (66,0.191602485661322) (67,0.185805557995481) (68,0.184639188235384) (69,0.183122151127591) (70,0.182798054780034) (71,0.182596454070236) (72,0.181215096664291) (73,0.171308973000295) (74,0.17085432901294) (75,0.168733264299268) (76,0.164620534873271) (77,0.164383723975954) (78,0.16399542698191) (79,0.163246825414923) (80,0.161890679492893) (81,0.157769017405501) (82,0.156395323608529) (83,0.153810926698249) (84,0.151926780809803) (85,0.151437719055964) (86,0.151254023563326) (87,0.150514250028973) (88,0.149748741563072) (89,0.149323328614955) (90,0.147352083253161) (91,0.147042278974939) (92,0.146098708000014) (93,0.145326603819254) (94,0.142105415457433) (95,0.14158641630601) (96,0.140998462622443) (97,0.140384418300912) (98,0.139192508573854) (99,0.139086656034165) (100,0.138939332226008) (101,0.138819666713349) (102,0.138395000179577) (103,0.138327503787112) (104,0.137835399057628) (105,0.13673914510788) (106,0.136189568784115) (107,0.135797397085528) (108,0.135797397085528) (109,0.133226885125715) (110,0.133226885125715) (111,0.132978234329738) (112,0.132588471510766) (113,0.132565405478609) (114,0.132555586297804) (115,0.132295636754383) (116,0.131876152691699) (117,0.130843854688872) (118,0.130420091309672) (119,0.130242858264535) (120,0.129752316208247) (121,0.129464190645955) (122,0.128766084233062) (123,0.128478426983163) (124,0.128196276074853) (125,0.126710573221491) (126,0.126594902513931) (127,0.126360739365299) (128,0.125489262809077) (129,0.125489262809077) (130,0.125009638503347) (131,0.123944656310067) (132,0.123113214583316) (133,0.123113214583316) (134,0.121265977001381) (135,0.121265977001381) (136,0.120906274212118) (137,0.120289223270426) (138,0.120154226456288) (139,0.119095002226852) (140,0.118842405606988) (141,0.118761587597711) (142,0.117194737121395) (143,0.117170367881576) (144,0.117127982757505) (145,0.116843332215068) (146,0.116723086037146) (147,0.116723086037146) (148,0.116634297433844) (149,0.116351018272029) (150,0.115094713106283) (151,0.114135135835074) (152,0.113676975986947) (153,0.11327607140674) (154,0.11271581066707) (155,0.112516250815146) (156,0.111119289056635) (157,0.111092270475185) (158,0.11038756748716) (159,0.11038756748716) (160,0.110015916812308) (161,0.109907951634579) (162,0.10841901177434) (163,0.108329839993284) (164,0.107635189629746) (165,0.107552205489853) (166,0.107475319353338) (167,0.107415637532463) (168,0.107256225778058) (169,0.107056884086967) (170,0.106871083323531) (171,0.105885645968964) (172,0.105801502461945) (173,0.105161251847082) (174,0.105035672144012) (175,0.105035672144012) (176,0.104711260418495) (177,0.104334291028475) (178,0.104285870663649) (179,0.103168476419661) (180,0.101685980222271) (181,0.101665239944975) (182,0.101273915523677) (183,0.10102239615337) (184,0.10089839746065) (185,0.100841751896186) (186,0.10058369576667) (187,0)};
\addlegendentry{hybrid}

\addplot[gray, dashed, domain=0:200]
    {0.1};
\addlegendentry{target quality}

\end{axis}
\end{tikzpicture}}
\caption{Approximation quality vs.\ number of solutions. Quality progression for the hybrid approximation versus Hyperboxing alone. Hybrid approximation started the Hyperboxing phase with 11 points from polyhedral sandwiching.}\label{fig:hyperboxingVsHybridClAc2p}
\end{figure}

As a comparison, we also ran the approximation using only Hyperboxing with the same target quality. The target quality was reached after 215 solutions -- more than 30 points more than what the hybrid scheme required. Figure \ref{fig:hyperboxingVsHybridClAc2p} shows the difference between the two approximations.

\begin{figure}[htbp]
    \centering
    \includegraphics[width=0.99\linewidth]{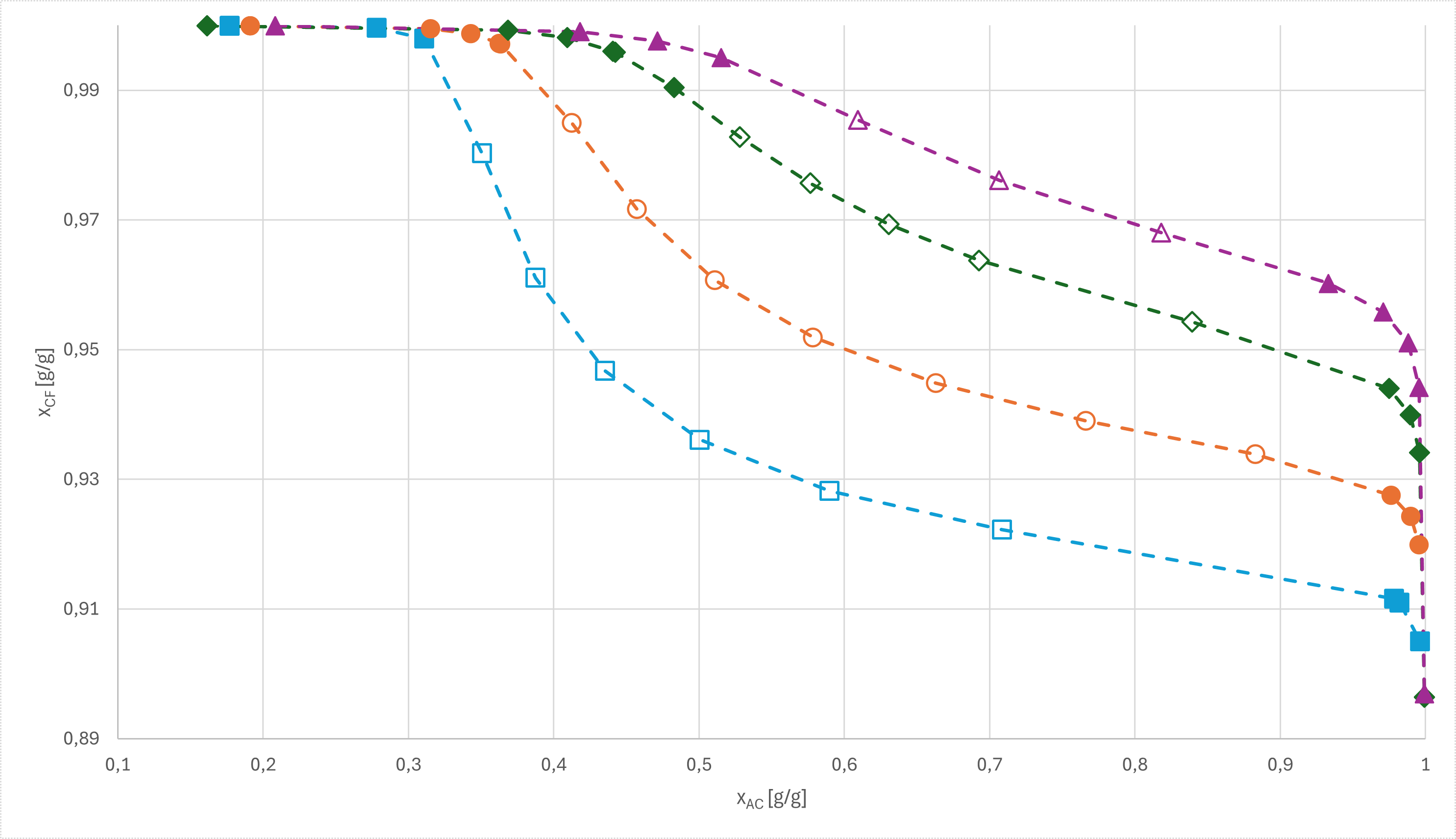}
    \caption{Pareto sets maximizing the purities of Chloroform and Acetone in their respective product streams. Full symbols show Pareto points in convex regions obtained from polyhedral sandwiching, and hollow symbols show points in the nonconvex region (Pascoletti-Serafini solutions).}
    \label{fig:qParetoSets}
\end{figure}

The depiction of the Pareto front in Figure \ref{fig:fullApproxClAc2p} makes it difficult to discern the non-convexities of the front. Illustrated in Figure \ref{fig:qParetoSets} are four 2D approximations of the product purities, with varying upper bound constraints to the heat duty in the range of \numrange{1200}{2000} kW. The resulting Pareto sets in Figure \ref{fig:qParetoSets} nicely depict the nonconvex shape of the Pareto front in terms of the level-sets for the heat duty. The nonconvexity becomes more pronounced for lower heat duties.

Pareto front approximation techniques have made a substantial impact in the field of chemical process engineering. For an example, we refer to \cite{Kur17}, where engineers at the Suisse company Lonza could save more than 10\% of the energy demand in a world scale production process while not compromising nor on product quality neither product quantity. Similar success stories have been experienced by companies using the implementation of \ac{MOO} algorithms as described above, but cannot be reported publicly due to confidentiality reasons. Both, from an industrial application point of view, and from a scientific perspective, the integration of mathematical \ac{MOO} technology in chemical process engineering lead to visible and measurable impact.

\section{Conclusions}

The work presented in this article summarizes three decades of methodological and applied research on \ac{MOO} at Fraunhofer ITWM and its industrial and clinical partners. At its core is a two-stage paradigm: (i) rigorous approximation of the Pareto front with explicit quality control, and (ii) interactive exploration of this approximation through Pareto navigation. For convex problems, our polyhedral sandwiching algorithms exploit weighted-sum scalarizations, inner/outer approximations and efficiently computable quality measures such as the $\varepsilon$‑indicator and the polyhedral gauge. For nonconvex, mixed-integer and even discontinuous problems, the Hyperboxing algorithm based on Pascoletti–Serafini scalarizations provides a robust alternative. The hybrid approximation strategy combines both worlds: it leverages the speed and structure of sandwiching to build a high-quality convex surrogate and uses Hyperboxing to fill in nonconvex regions, achieving high-quality front approximations with potentially far fewer expensive evaluations than Hyperboxing alone.

On top of these approximation techniques, we have developed navigation methods that turn precomputed Pareto sets into a practical decision-support environment. For convex fronts, navigation is formulated as a sequence of small linear programs; for nonconvex fronts, Delaunay-based triangulations and ray-tracing enable real-time traversal of continuous, piecewise-linear approximations, and patch navigation extends this to mixed-integer settings with multiple convex “patches”. Across all variants, a slider-based user interface converts intuitive actions (improving an objective and imposing bounds) into mathematically well-defined navigation moves with guaranteed proximity to the true Pareto set. This closes the loop between advanced multi-objective algorithms and the actual decision-making needs of domain experts. The practical applications presented in this work show how to investigate and explore trade-offs for real world problems.

Looking ahead, several methodological and applied directions appear particularly promising. On the algorithmic side, ongoing work on Hyperboxing and navigation for general domination cones, more sophisticated scalarizations, and improved quality estimators will further broaden applicability and robustness, especially for highly nonconvex and mixed-integer problems. A very interesting new field is the coupling of the approximation and navigation techniques with uncertainty quantification, and robust or adjustable optimization in a user-focussed way.

\backmatter

\bmhead{Funding}
Part of this work was funded by the Deutsche Forschungsgemeinschaft (DFG, German Research Foundation) GRK 2982, 516090167 “Mathematics of Interdisciplinary Multiobjective Optimization”

\bmhead{Acknowledgements}
We thank Norbert Asprion for insightful discussions about the industrial perspective on flowsheet simulation.


\bibliography{mco_bib}

@article{AllEhr17,
    author = {Allmendinger, R. and Ehrgott, M. and Gandibleux, X. and Geiger, M. J. and Klamroth, K. and Luque, M.},
    title = {Navigation in multiobjective optimization methods},
    journal = {Journal of Multi‐Criteria Decision Analysis},
    year = {2017}
}

@article{bortz2014multi,
  title={Multi-criteria optimization in chemical process design and decision support by navigation on Pareto sets},
  author={Bortz, Michael and Burger, Jakob and Asprion, Norbert and Blagov, Sergej and B{\"o}ttcher, Roger and Nowak, Uwe and Scheithauer, Andreas and Welke, Richard and K{\"u}fer, K-H and Hasse, Hans},
  journal={Computers \& chemical engineering},
  volume={60},
  pages={354--363},
  year={2014},
  publisher={Elsevier}
}

@Inbook{ByrNocWal06,
author={Byrd, Richard H. and Nocedal, Jorge and Waltz, Richard A.},
title={Knitro: An Integrated Package for Nonlinear Optimization},
bookTitle={Large-Scale Nonlinear Optimization},
year={2006},
publisher={Springer US},
pages={35--59}
}

@article{ColBon21,
	author = {Collicott,~C. and Bonacker,~E. and Lammel,~I. and Teichert,~K. and Walzcak,~M. and Süss,~P.},
	title = {Interactive navigation of multiple convex patches},
	journal = {Journal of Multi‐Criteria Decision Analysis},
	volume = {28},
	number = {5-6},
	pages = {311-321},
	year = {2021}
}

@article{10.1186/2047-217X-3-37,
    author = {Craft, David and Bangert, Mark and Long, Troy and Papp, Dávid and Unkelbach, Jan},
    title = {Shared data for intensity modulated radiation therapy (IMRT) optimization research: the CORT dataset},
    journal = {GigaScience},
    volume = {3},
    number = {1},
    pages = {2047-217X-3-37},
    year = {2014},
    month = {12},
    issn = {2047-217X},
    doi = {10.1186/2047-217X-3-37},
    url = {https://doi.org/10.1186/2047-217X-3-37},
}

@misc{Dachert.2020,
 author = {D{\"{a}}chert, Kerstin and Teichert, Katrin},
 date = {01.04.2020},
 title = {An improved hyperboxing algorithm for calculating a Pareto front  representation},
 url = {http://arxiv.org/pdf/2003.14249v1},
 year = {2020}
}

@article{EskMie10,
    author = {Eskelinen, P. and Miettinen, K. and Klamroth, K. and Hakanen, J.},
    title = {Pareto navigator for interactive nonlinear multiobjective optimization},
    journal = {OR Spectrum},
    volume = {32},
    pages = {211–227},
    year = {2010}
}

@article{finlayson2000mathematics,
  title={Mathematics in chemical engineering},
  author={Finlayson, Bruce A and Biegler, Lorenz T and Grossmann, Ignacio E and K{\"u}fer, Karl-Heinz and Bortz, Michael},
  journal={Ullmann's Encyclopedia of Industrial Chemistry},
  pages={1--161},
  year={2000},
  publisher={Wiley Online Library}
}

@article{HarMie19,
    author = {Hartikainen, M. and Miettinen, K. and Klamroth, K.},
    title = {Interactive nonconvex pareto navigator for multiobjective optimization},
    journal = {European Journal of Operational Research},
    volume = {275},
    pages = {238–251},
    year = {2019}
}

@inproceedings{hegner1985chemasim,
  title={CHEMASIM--experience with BASF’s simultaneous process simulator},
  author={Hegner, B and Schoenmakers, H},
  booktitle={Inst. Chem. Eng. Symp. Ser},
  volume={92},
  pages={365--375},
  year={1985}
}

@article{Klamroth.2003,
 author = {Klamroth, Kathrin and Tind, Jørgen and Wiecek, Margaret M.},
 year = {2002},
 title = {Unbiased approximation in multicriteria optimization},
 pages = {413--437},
 volume = {56},
 number = {3},
 issn = {1432-2994},
 journal = {Mathematical Methods of Operations Research},
 doi = {10.1007/s001860200217}
}

@article{KorWal88,
    author = {Korhonen, P. and Wallenius, J. },
    title = {A pareto race},
    journal = {Naval Research Logistics},
    volume = {35(6)},
    pages = {615–623},
    year = {1988}
}

@inproceedings{KueHamBort2001,
    author = {K{\"{u}}fer,~K.~H. and Hamacher,~H. and Bortfeld, T.},
    title = {A Multicriteria Optimization Approach for Inverse Radiotherapy Planning},
    booktitle = {Operations Research Proceedings. Operations Research Proceedings, vol 2000. Springer, Berlin, Heidelberg},
    year = {2001},
    doi = {https://doi.org/10.1007/978-3-642-56656-1_1}
}

@article{Kur17,
    author = {von Kurnatowski, Martin and Bortz, Michael and Scherrer, Alexander and Hoffmann, Anna and Lorenz, Hilke-Marie and Caraucan, Miguel and Gr\"utzner, Thomas and K\"unzle, Niklaus and K\"ufer, Karl-Heinz },
    title = {Multi-criteria Optimization of an Industrial World-Scale Process},
    journal = {Chemie Ingenieur Technik},
    volume = {89},
    number = {3},
    year = {2017},
    doi = {https://doi.org/10.1002/cite.201700016}
}

@article{lammel2025efficient,
  title={Efficient Approximation Quality Computation for Sandwiching Algorithms for Convex Multicriteria Optimization},
  author={Lammel, Ina and K{\"u}fer, Karl-Heinz and S{\"u}ss, Philipp},
  journal={Journal of Optimization Theory and Applications},
  volume={204},
  number={3},
  pages={41},
  year={2025},
  publisher={Springer}
}

@phdthesis{lammel2024approximation,
  title={Approximation of Pareto surfaces in multicriteria optimization},
  author={Lammel, Ina},
  year={2024},
  school={RPTU Kaiserslautern}
}

@article{lammel2024patch,
  title={An approximation algorithm for multiobjective mixed-integer convex optimization},
  author={Lammel, Ina and K{\"u}fer, Karl-Heinz and S{\"u}ss, Philipp},
  journal={Mathematical Methods of Operations Research},
  volume={100},
  number={1},
  pages={321--350},
  year={2024},
  publisher={Springer}
}

@article{https://doi.org/10.1002/pro6.1129,
author = {Li, Gaofeng and Li, Yexiong and Wang, Junjie and Gao, Xianshu and Zhong, Qiuzi and He, Liru and Li, Chunmei and Liu, Ming and Liu, Yueping and Ma, Mingwei and Wang, Hao and Wang, Xuan and Zhu, Hui},
title = {Guidelines for radiotherapy of prostate cancer (2020 edition)},
journal = {Precision Radiation Oncology},
volume = {5},
number = {3},
pages = {160-182},
doi = {https://doi.org/10.1002/pro6.1129},
url = {https://onlinelibrary.wiley.com/doi/abs/10.1002/pro6.1129},
eprint = {https://onlinelibrary.wiley.com/doi/pdf/10.1002/pro6.1129},
year = {2021}
}

@article{MieEsk10,
    author = {Miettinen, K. and Eskelinen, P. and Ruiz, F. and Luque, M.},
    title = {Nautilus method: An interactive technique in multiobjective optimization based on the nadir point},
    journal = {European Journal of Operational Research},
    volume = {206(2)},
    pages = {426–434},
    year = {2010}
}

@article{MonKue08,
  author = {Monz,~M. and K{\"{u}}fer,~K.~H. and Bortfeld,~T.~R. and Thieke,~C.},
  title = {Pareto navigation - algorithmic foundation of interactive multi-criteria {IMRT} planning},
  journal = {Phys. Med. Biol.},
  year = {2008},
  volume = {53},
  pages = {985-998}
}

@article{NowKue20,
  author = {Nowak,~D. and K{\"{u}}fer,~K.~H.},
  title = {A Ray Tracing technique for the navigation on a non-convex Pareto front},
  journal = {arXiv preprint arXiv:2001.03634},
  year = {2020}
}

@article{NowTei23,
  author = {Nowak,~D. and Teichert,~K. and Asprion,~N. and Bortz,~M.},
  title = {Rather the Rule than the Exception: Non‐Convex Pareto Sets and their Navigation in Distillation Processes},
  journal = {Chemie Ingenieur Technik},
  year = {2023},
  volume = {95(3)},
  pages = {381-390}
}

@article{PascolettiSerafini.1984,
	author = {Pascoletti, A. and Serafini, P.},
	year = {1984},
	title = {Scalarizing Vector Optimization Problems},
	pages = {499--524},
	volume = {42},
	journal = {Journal of Optimization Theory and Applications},
	doi = {10.1007/BF00934564}
}

@article{serna2009trade,
	title={Trade-off bounds for the Pareto surface approximation in multi-criteria IMRT planning},
	author={Serna, JI and Monz, Michael and K{\"u}fer, Karl-H and Thieke, C},
	journal={Physics in Medicine \& Biology},
	volume={54},
	number={20},
	pages={6299},
	year={2009},
	publisher={IOP Publishing}
}

@article{ulus2018tractability,
	title={Tractability of convex vector optimization problems in the sense of polyhedral approximations},
	author={Ulus, Firdevs},
	journal={Journal of Global Optimization},
	volume={72},
	number={4},
	pages={731--742},
	year={2018},
	publisher={Springer}
}

@phdthesis{Schu25,
  author={Schubert, M.},
  title={Reoptimization of Multi-Criteria Proton Therapy Plans Including Linear Energy Transfer and Relative Biological Effectiveness},
  school={RPTU Kaiserslautern},
  year={2025},
  ISBN={978-3-8396-2112-7},
  DOI={10.24406/publica-4667},
  publisher={Fraunhofer Verlag}
}

@phdthesis{serna2011multiobjective,
	author       = {Serna Hernandez, Jorge Ivan}, 
	title        = {Multi-objective optimization in Mixed
	Integer Problems
	with application to the
	Beam Selection Optimization Problem in IMRT},
	school       = {TU Kaiserslautern},
	year         = 2011
}

@phdthesis{Teichert.2013,
	author = {Teichert, Katrin},
	year = {2013},
	title = {A hyperboxing Pareto approximation method applied to radiofrequency ablation treatment planning},
	address = {Germany},
	school = {{TU Kaiserslautern}},
	type = {Dissertation}
}

@article{matRad2017,
    title = {Development of the open-source dose calculation and optimization toolkit {{matRad}}},
    author = {Wieser, Hans-Peter and Cisternas, Eduardo and Wahl, Niklas and Ulrich, Silke and Stadler, Alexander and Mescher, Henning and M{\"u}ller, Lucas-Raphael and Klinge, Thomas and Gabrys, Hubert and Burigo, Lucas and Mairani, Andrea and Ecker, Swantje and Ackermann, Benjamin and Ellerbrock, Malte and Parodi, Katia and J{\"a}kel, Oliver and Bangert, Mark},
    year = {2017},
    journal = {Medical Physics},
    volume = {44},
    number = {6},
    pages = {2556--2568},
    issn = {2473-4209},
    doi = {10.1002/mp.12251},
}

@book{Ehrgott05,
	author = {Ehrgott, Matthias},
	doi = {10.1007/3-540-27659-9},
	doi2 = {https://doi.org/10.1007/3-540-27659-9}  ,
	isbn = {978-3-540-21398-7},
    address   = {Berlin, Heidelberg},
	publisher = {Springer},
	title = {Multicriteria Optimization},
	year = {2005}
}

@book{miettinen2012nonlinear,
	title={Nonlinear Multiobjective Optimization},
	author={Miettinen, Kaisa},
	year={2012},
	publisher={Springer Science \& Business Media},
    address={New York}
}

@incollection{bookMiB2022,
title = {Chapter 3 - {T}hinking multicriteria—{A} jackknife when it comes to optimization},
editor = {Michael Bortz and Norbert Asprion},
booktitle = {Simulation and Optimization in Process Engineering},
publisher = {Elsevier},
address = {Amsterdam},
pages = {57-75},
year = {2022},
isbn = {978-0-323-85043-8},
doi = {https://doi.org/10.1016/B978-0-323-85043-8.00012-X},
url = {https://www.sciencedirect.com/science/article/pii/B978032385043800012X},
author = {Norbert Asprion and Michael Bortz}
}

@article{MCOBASF2014,
title = {Multi-criteria optimization in chemical process design and decision support by navigation on Pareto sets},
journal = {Computers \& Chemical Engineering},
volume = {60},
pages = {354-363},
year = {2014},
issn = {0098-1354},
doi = {https://doi.org/10.1016/j.compchemeng.2013.09.015},
url = {https://www.sciencedirect.com/science/article/pii/S0098135413002962},
author = {M. Bortz and J. Burger and N. Asprion and S. Blagov and R. Böttcher and U. Nowak and A. Scheithauer and R. Welke and K.-H. Küfer and H. Hasse}
}

@article{MCO_Nav_2014,
author = {Burger, Jakob and Asprion, Norbert and Blagov, Sergej and Böttcher, Roger and Nowak, Uwe and Bortz, Michael and Welke, Richard and Küfer, Karl-Heinz and Hasse, Hans},
title = {Multi-Objective Optimization and Decision Support in Process Engineering – Implementation and Application},
journal = {Chemie Ingenieur Technik},
volume = {86},
number = {7},
pages = {1065-1072},
doi = {https://doi.org/10.1002/cite.201400008},
url = {https://onlinelibrary.wiley.com/doi/abs/10.1002/cite.201400008},
eprint = {https://onlinelibrary.wiley.com/doi/pdf/10.1002/cite.201400008},
year = {2014}
}

@misc{Schwientek2026Robust,
      title={On Computing and Pricing of Adjustable Robust Chemical Process Designs}, 
      author={Jan Schwientek and Katrin Teichert and Jan Schröder and Johannes Höller and Patrick Schwartz and Norbert Asprion and Pascal Schäfer and Martin Wlotzka and Michael Bortz},
      year={2026},
      eprint={2512.15318},
      archivePrefix={arXiv},
      primaryClass={math.OC},
      url={https://arxiv.org/abs/2512.15318}, 
}

@article{Bortz2017Uncertainties,
author = {Bortz, M. and Burger, J. and von Harbou, E. and Klein, M. and Schwientek, J. and Asprion, N. and B{\"o}ttcher, R. and K{\"u}fer, K.-H. and Hasse, H.},
title = {Efficient Approach for Calculating Pareto Boundaries under Uncertainties in Chemical Process Design},
journal = {Industrial \& Engineering Chemistry Research},
volume = {56},
number = {44},
pages = {12672-12681},
year = {2017},
doi = {10.1021/acs.iecr.7b02539},

URL = { 
    
        https://doi.org/10.1021/acs.iecr.7b02539
    
    

},
eprint = { 
    
        https://doi.org/10.1021/acs.iecr.7b02539
    
    

}

}

\end{document}